\documentclass[11pt,twoside]{article}
\usepackage{amsmath,amssymb,amsthm,mathtools}
\usepackage{enumitem,booktabs}
\usepackage{graphicx,float}
\usepackage{tikz}
\usetikzlibrary{arrows.meta}
\usepackage[sort,nocompress,nospace]{cite}
\usepackage[colorlinks=true,linkcolor=blue,citecolor=blue,urlcolor=blue]{hyperref}
\usepackage[nameinlink,capitalize]{cleveref}

\allowdisplaybreaks[4]
\numberwithin{equation}{section}
\newtheorem{theorem}{Theorem}[section]
\newtheorem{lemma}[theorem]{Lemma}

\newtheorem{corollary}[theorem]{Corollary}
\newtheorem{maintheorem}[theorem]{Theorem}
\theoremstyle{definition}

\theoremstyle{remark}
\newtheorem{remark}[theorem]{Remark}
\crefname{maintheorem}{Theorem}{Theorems}
\crefname{assumption}{Assumption}{Assumptions}
\newcommand{\R}{\mathbb R}

\newcommand{\Om}{\Omega}
\newcommand{\eps}{\varepsilon}
\newcommand{\loc}{\mathrm{loc}}

\newcommand{\dist}{\operatorname{dist}}
\newcommand{\dd}{\,\mathrm{d}}

\begin{document}
\title{Ignition Fronts Through Perforated Walls:\\
Dimensional Effects, Blocking and Complete Invasion}
\author{Wei-Jie Sheng\thanks{Corresponding author
		(E-mail address: shengwj09@hit.edu.cn).}
\\
\footnotesize{School of Mathematics, Harbin Institute of Technology}, \\
\footnotesize{Harbin, Heilongjiang, 150001, People's Republic of China}}
\date{}

\maketitle
\begin{abstract}
This paper is concerned with an ignition front approaching a perforated wall of finite
thickness with homogeneous Neumann boundary conditions. We first show that 
there is a unique entire solution originating from a planar front  
and that it increases to a stationary profile \(v\)
as \(t\to+\infty\). We then show that  \(v\equiv1\)
if the wall has at least \(N-2\)
linearly independent transverse period vectors, 
regardless of the size of the openings. This threshold
is sharp. We prove that a sufficiently small
opening can block the front in \(\R^3\) and  
that a sufficiently wide passage ensures rightward propagation
in every dimension. For \(N\ge4\), we construct a wall 
for which the front propagates
to the right while \(v\) tends to zero along a transverse ray.
Finally, we show that the bistable dichotomy
between propagation and blocking can fail for ignition
by constructing a wall with sparse round openings for which
\(v(x_1,y)\to 0\) as \(x_1\to+\infty\) for every fixed \(y\in\R^2\),
but the convergence is not uniform in \(y\) in \(\R^3\). 
\end{abstract}


\section{Introduction and main results}\label{sec:intro}
We consider propagation phenomena of the following problem
\begin{equation}\label{eq:intro-pde}
 \begin{cases}
 u_t=\Delta u+f(u) &\text{in }\R\times\Om,\\
 \partial_\nu u=0 &\text{on }\R\times\partial\Om,
 \end{cases}
\end{equation}
where
\begin{equation}\label{eq:intro-geometry}
 \begin{gathered}
 \Om=\R^N\setminus K,\ \ K\subset S\ \text{closed},\ \ S=[0,M]\times\R^{N-1}\ \ \text{for some }M>0,\\
 \Om\ \text{is connected and has uniformly } C^{2,\alpha}\text{ boundary for some \(0<\alpha<1\)}.
 \end{gathered}
\end{equation}
The set \(K\) is the solid wall, and \(\nu\) is the outward normal to \(\Om\). 
Both half-spaces \(\{x_1<0\}\) and \(\{x_1>M\}\) lie in \(\Om\).
We assume that \(\Om\) has a uniformly \(C^{2,\alpha}\) boundary.
Here and after, we write \(x=(x_1,y)\in\R\times\R^{N-1}\) with \(N\ge2\).
We assume that there is \(\theta\in(0,1)\) such that 
\begin{equation}\label{eq:intro-f}
 \begin{gathered}
 f\in C^1([0,1]),\ \ 
 f=0\ \hbox{on }[0,\theta]\cup\{1\},\ \ 
 f>0\ \hbox{on }(\theta,1),\ \ f'(1)<0 .
 \end{gathered}
\end{equation}

It is known from \cite{Kanel,AW,BN} that 
for each \(e\in\mathbb S^{N-1}\), the equation \(u_t=\Delta u+f(u)\) in \(\R^N\)
admits a planar traveling wave \(u(t,x)=\phi(z)\), where \(z=x\cdot e-ct\).
The speed \(c>0\) is unique, and the profile \(\phi\) is strictly decreasing
and unique up to translation. We fix the translation by requiring
\(\phi(0)=\theta\). The profile then satisfies
\[
 \phi''+c\phi'+f(\phi)=0,\ \ 
 \phi(-\infty)=1,\ \ \phi(+\infty)=0,\ \ \phi(0)=\theta.
\]
Since \(0<\phi(z)\le\theta\) for \(z\ge0\), the equation on this half-line
reduces to \(\phi''+c\phi'=0\). It then follows from the conditions 
at \(0\) and \(+\infty\) that
\begin{equation}\label{eq:wave-cold-tail}
 \phi(z)=\theta e^{-cz},\ \ \phi'(z)=-c\theta e^{-cz},\ \ z\ge0.
\end{equation}
Berestycki, Nicolaenko and Scheurer \cite{bns}
proved the existence of one-dimensional combustion waves and identified
the free-boundary problem obtained in the limit of high activation energy.
Mellet, Nolen, Roquejoffre and Ryzhik \cite{MNRR} proved exponential
convergence to a translate of the ignition wave for front-like initial data
with an exponentially decaying cold tail.

A front connecting \(1\) and \(0\) in \(\mathbb R^N\), is called
a \emph{nonplanar traveling front} if, after a rotation of coordinates,
it has the form \(u(t,x_1,y)=\Phi(x_1-st,y)\), \((x_1,y)\in\mathbb R\times\mathbb R^{N-1}\)
where \(s\) is constant and, for some \(\lambda\in(0,1)\), the level set
\(\big\{(x_1,y)\in\mathbb R^N:\Phi(x_1,y)=\lambda\big\}\)
is not an affine hyperplane. 
For each \(0<\alpha<\pi/2\), Bonnet and Hamel
\cite{BonnetHamel} first constructed a conical ignition front
in \(\R^2\) with opening angle \(2\alpha\) and speed \(c/\sin\alpha\),
where \(c\) is the planar front speed.
Hamel, Monneau and Roquejoffre \cite{HMRconical} proved that a
conical front is exponentially stable when the initial perturbation decays
exponentially in space and the initial datum lies below a translate of the
front. Wang and Bu \cite{WangBu} studied V-shaped ignition fronts in 
\(\R^2\) and pyramidal fronts in \(\R^3\). 
Other related results can be referred to \cite{BuWang,ZBW}.

It should be mentioned that 
the planar and nonplanar traveling fronts described above share a common
property: the
solution approaches the hot state \(1\) on one side and the cold state \(0\)
on the other as the distance from the interface tends to infinity, 
uniformly in time. 
Berestycki and Hamel in their seminal works \cite{BH1,BH2} introduced the notion of a
\emph{transition front} to unify planar and nonplanar traveling fronts
and to describe propagation in heterogeneous media or in general domains.
See also Shen \cite{S} for
a related one-dimensional theory in random media.
A transition front connecting two stationary solutions \(p^-\) and \(p^+\)
of the same problem is a classical entire solution \(u\) satisfies
the following property, where \(\inf_{x\in\Om}(p^-(t,x)-p^+(t,x))>0\) for every
\(t\in\R\). At each time \(t\), an interface
\(\Gamma_t\) separates \(\Om\) into two unbounded open sets \(\Om_t^-\) and \(\Om_t^+\)
satisfying the geometry specified in \cite[Definition~1.1]{BH2}, and
\[
  u(t,x)-p^\pm(t,x)\to0
  \ \ \text{as }d_{\Om}(x,\Gamma_t)\to\infty,\ \  x\in\Om_t^\pm,
\]
uniformly in \(t\in\R\).
Here \(d_{\Om}\) is the distance measured along paths in \(\Om\). 
As  a consequence, for each
\(0<\varepsilon<1/2\), the region where \(p^++\varepsilon\le u(t,x)\le p^--\varepsilon\)
then stays within a bounded distance of \(\Gamma_t\) for all \(t\).
This definition allows both the position and the shape of the interface
to vary with time. For instance, Hamel \cite{Hamel2016} constructed a
bistable transition front in \(\R^2\) that behaves like three planar
fronts moving in different directions as \(t\to-\infty\) and converges
to a V-shaped traveling front as \(t\to+\infty\). 
Bu, Guo and Wang \cite{BGW} studied transition fronts in \(\R^N\) 
for the homogeneous ignition equation,
whose shape changes with time. They also proved that every
transition front connecting \(1\) and \(0\) in \(\R^N\) has the same global
mean speed \(c\) as the planar wave. 
Such solutions have been constructed by Sheng and Guo \cite{sg}
for a time-periodic scalar equation, Sheng and Wang \cite{sw} for monotone systems, and
by Sheng, Wang and Wang \cite{sww} for time-periodic Lotka--Volterra competition systems.

We now turn to consider how the geometry of an unbounded domain 
affects the propagation of a planar front arriving from the left. 
Taking \(e=e_1\), we call a classical entire solution \(u\) of
\eqref{eq:intro-pde} with \(0<u<1\) an \emph{incoming solution} if it
approaches the planar wave arriving from the left in the sense that
\begin{equation}\label{eq:intro-incoming}
 \lim_{t\to-\infty}\sup_{x\in\Om}|u(t,x)-\phi(x_1-ct)|=0.
\end{equation}
Berestycki, Hamel and Matano \cite{BMH} studied an 
incoming planar bistable wave in  exterior domains. 
They proved that if the compact obstacle is 
star-shaped or directionally convex with respect to a hyperplane, 
the solution invades the whole exterior domain and converges 
uniformly there to the incoming planar wave as \(t\to+\infty\).
For ignition reactions, Yan and Sheng \cite{YS}
proved that an incoming V-shaped front recovers its profile under complete
invasion. Jia, Wang and Bu \cite{JWB} proved that
 the entire solution approaching a time periodic planar 
front as \(t\to-\infty\) invades the whole exterior domain 
for every smooth compact obstacle for time periodic ignition reactions. 
In a cylinder \(\Om\) with varying cross-section, Berestycki, Bouhours
and Chapuisat \cite{BBC} proved that the incoming bistable
front can be blocked if the passage is sufficiently narrow.
 Hamel and Zhang
\cite{FZ} established a dichotomy between complete propagation and blocking
for bistable fronts in funnel-shaped domains. For related results in
exterior domains, see \cite{Li,jsw,JBB,ys2,JWZ,LZS}, and for cylindrical domains and 
funnel-shaped domains, see \cite{swwcv,LXL,SHENGW,Li2} and references therein.

Very recently, Berestycki, Hamel and Matano \cite{BHM} studied the propagation of a
bistable front through a perforated wall of finite thickness. They proved
that the stationary profile converges either to \(1\) or to \(0\) as
\(x_1\to+\infty\), uniformly in the transverse variables. In addition, they showed that
a sufficiently
wide passage ensures rightward propagation, while sufficiently narrow
openings can block the front even if they are repeated periodically
along the wall. They also proved that 
a bounded reservoir with a sufficiently narrow entrance
can prevent complete invasion even when the front propagates to the right. 
Motivated by these results in \cite{BHM} and Ducasse and
Rossi \cite{DR} for nonnegative reactions in domains
periodic in all spatial directions, we ask how the geometry of the wall
affects propagation when \(f\) vanishes on \([0,\theta]\). 
In fact, we prove that complete invasion occurs whenever
the wall has at least \(N-2\) linearly independent transverse periods,
regardless of the size of the openings. In dimensions \(N\ge3\), a
single sufficiently small opening can block the front. The threshold \(N-2\) is sharp. 
For each integer \(0\le r<N-2\), we construct a wall that blocks the incoming front.
For \(N\le3\), rightward propagation implies complete invasion. For each \(N\ge4\), 
we construct a wall where the front propagates to the right while its 
stationary profile tends to zero along a transverse ray.
Finally, for sparse arrays of small round openings
in \(\R^3\), we give a necessary and sufficient condition on the
distances between the opening centers for the stationary profile to
converge uniformly to zero far to the right of the wall.
Thus the bistable dichotomy can fail for ignition.

We now state the main results, beginning with the existence and uniqueness of the incoming solution.
A nonzero vector \(\eta\in\mathbb R^{N-1}\) is called a transverse period
of the wall \(K\) if \(K+(0,\eta)=K\).

\begin{maintheorem}\label{main:exist}
Assume that \eqref{eq:intro-geometry}--\eqref{eq:intro-f} hold. Then there is a unique
incoming solution \(u\) of \eqref{eq:intro-pde}. It satisfies \(u_t\ge0\) and
\(u(t,\cdot)\to v\) locally uniformly on \(\overline\Om\) as \(t\to\infty\),
where \(0<v\le1\) and
\begin{equation}\label{eq:intro-stationary}
 -\Delta v=f(v)\ \text{in }\Om,\ \ 
 \partial_\nu v=0\ \text{on }\partial\Om .
\end{equation}
Moreover, \(v(x_1,y)\to1\) as \(x_1\to-\infty\) uniformly in \(y\in\R^{N-1}\).
For every transverse period \(\eta\) of \(K\), we have \(u(t,x_1,y+\eta)=u(t,x_1,y)\)
for all \(t\in\mathbb R\) and \((x_1,y)\in\overline{\Om}\), and
\(v(x_1,y+\eta)=v(x_1,y)\) for all   \((x_1,y)\in\overline{\Om}\).
\end{maintheorem}

In the sequel, \(u\) denotes the incoming solution and \(v\) is the 
stationary limit. We say that \emph{complete invasion} occurs if
\begin{equation}\label{complete}
v(s,y)\equiv 1 \ \ \text{on \(\overline\Om\).}
\end{equation}
We say that the wave
\emph{propagates to the right} if
\begin{equation}\label{rightp}
 \lim_{s\to+\infty}\sup_{y\in\R^{N-1}} |v(s,y)-1|=0 .
\end{equation}
It is \emph{blocked} if 
\begin{equation}\label{block}
v(s,y)\to0\ \ \text{as \(s\to+\infty\) uniformly in \(y\).}
\end{equation}
Let \(\Lambda\subset\R^{N-1}\) be a lattice of rank \(r\) with
\(0\le r\le N-1\). We say that \(K\) is \(\Lambda\)-periodic in the
transverse variables if
\begin{equation}\label{eq:wall-periodicity}
  K+(0,\ell)=K \ \ \text{for every }\ell\in\Lambda.
\end{equation}
For \(r=0\), we take \(\Lambda=\{0\}\).

\begin{maintheorem}\label{main:invasion}
Suppose \(K\) satisfies \eqref{eq:wall-periodicity} and \(N-r\le2\).
Then the incoming solution \(u\) invades completely in the sense of \eqref{complete}.
let \(U\) be the solution with bounded uniformly continuous
initial datum \(0\le u_0\le1\). If
\[
  \inf_{x_1\le-A,\,y\in\R^{N-1}}u_0(x_1,y)>\theta
  \quad\text{for some }A>0,
\]
then \(U(t,\cdot)\to1\) locally uniformly on \(\overline\Om\)
as \(t\to+\infty\).
\end{maintheorem}

Berestycki, Hamel and Matano \cite[Theorem~5]{BHM} showed that
sufficiently narrow openings can block a bistable front even when
the wall has \(N-1\) linearly independent transverse periods.
For the ignition
equation on the same domain, \cref{main:invasion} implies that \(v\equiv1\).
In fact, \(N-2\) linearly independent transverse
periods suffice for complete invasion,
regardless of the size of the openings. 
Thus complete invasion requires no periodicity in dimension two,
and a single nonzero transverse period suffices in dimension three.

We next give a sufficient condition for blocking. Let
\[
  O=\{y\in\R^{N-1}:(M,y)\in\Om\},
\]
so that \(\{M\}\times O\) is the cross-section of \(\Om\) at \(x_1=M\).
For \(a>0\), let \(B'_a(y)\) denote the open ball of radius \(a\)
centered at \(y\) in \(\R^{N-1}\).
Assume that \(O\) is contained in a ball of radius \(\eps/2\) for some
\(\eps>0\). After a transverse translation,
we have
\begin{equation}\label{eq:outlet-condition}
  O\subset B'_{\eps/2}(0).
\end{equation} 
Set \(P=(M,0)\). Assume further that the right face of the wall is flat
outside \(B'_{\eps/2}(0)\), in the sense that for every \(q=(M,y)\)
with \(|y|\ge\eps/2\), there exists \(\eta>0\) such that
\begin{equation}\label{eq:flat-right-face}
  B_\eta(q)\cap\Om=B_\eta(q)\cap\{x_1>M\}.
\end{equation}
Let \(N\ge3\) and fix \(p\in(0,N-2)\). Define \(\eps_*>0\) by
\begin{equation}\label{eq:main-epsilon}
  \eps_*^2=
  \frac{p(N-2-p)(1-\theta/2)(\theta/2)^{1+2/p}}
       {\max_{s\in[0,1]} f(s)}.
\end{equation}
The following theorem shows that the incoming wave is blocked if
\(\eps\le\eps_*\).

\begin{maintheorem}\label{main:block}
Assume \eqref{eq:outlet-condition} and \eqref{eq:flat-right-face}.
If  \(0<\eps\le\eps_*\), then the
incoming wave is blocked in the sense of \eqref{block}. 
More precisely,
\[
  u(t,x)\le \min\left\{1,\left(\frac{\eps}{|x-P|}\right)^p\right\},
  \ \ t\in\R,\ x\in\Om \ \text{with}\  x_1>M.
\]
Moreover, there exist \(A,C,R>0\) such that
\[
  \left|v(x)-A|x-P|^{2-N}\right|\le C|x-P|^{1-N}
  \ \ \ \text{for all}\  x\ \text{with}\ x_1\ge M\ \text{and}\ |x-P|\ge R.
\]
\end{maintheorem}
More generally, suppose that for some integer \(m\ge1\), there exist
\(y_1,\ldots,y_m\in\R^{N-1}\) and \(\eps_1,\ldots,\eps_m>0\) such that
\[
  O\subset\bigcup_{j=1}^m B'_{\eps_j/2}(y_j),
  \ \ \sum_{j=1}^m\eps_j^p\le\eps_*^p.
\]
If the right face is flat outside this union in the sense of
\eqref{eq:flat-right-face}, then the incoming wave is blocked by
\eqref{eq:finite-barrier-bound}.

For \(N-r\ge3\), let \(K\subset\R^{N-r}\) be a blocking wall with a
single round passage. The product wall \(K\times\R^r\) yields the
following corollary.

\begin{corollary}\label{cor:periodic-blocking}
For every \(N\ge3\) and every integer \(0\le r\le N-3\), there exists
a smooth wall \(K\subset[0,M]\times\R^{N-1}\) such that the incoming
wave is blocked in the sense of \eqref{block} and the transverse
period vectors of \(K\) span an \(r\)-dimensional subspace of
\(\R^{N-1}\).
\end{corollary}

This corollary, together with \cref{main:invasion}, show that \(N-2\)
is the smallest number of linearly independent transverse periods that
guarantees complete invasion for every wall satisfying \eqref{eq:intro-geometry}.

 We next show that a sufficiently wide passage ensures rightward propagation.
Let \(E\subset S\) be closed and \(R>0\), where \(S\) is defined in \eqref{eq:intro-geometry}.
We say that \(E\) admits a \emph{passage of radius \(R\)} if there exists
a continuous path \(\gamma:[0,1]\to\R^N\) such that
\begin{equation}\label{eq:large-path}
 \gamma_1(0)<0,\ \  \gamma_1(1)>M,\ \ 
 \min_{0\le s\le1}\dist(\gamma(s),E)\ge R.
\end{equation}
Thus the open ball \(B_R(\gamma(s))\) stays in \(\R^N\setminus E\)
as  the center moves from \(\{x_1<0\}\) to \(\{x_1>M\}\).
Let \(R_0(f)\) be the smallest radius \(R>0\) for which the Dirichlet problem
\[
 -\Delta\psi=f(\psi)\ \ \text{in }B_R,\ \ 
 \psi=0\ \ \text{on }\partial B_R
\]
has a solution satisfying \(0<\psi<1\) in \(B_R\).
A set has \emph{locally zero Sobolev \(2\)-capacity} if each of its
compact subsets has zero capacity in the sense of
\cite[Definition~4.1]{BHM}.
The following theorem shows that the incoming wave propagates to the
right if the wall admits a passage of radius \(R_0(f)\).

\begin{maintheorem}\label{main:large-passage}
If \(K\) has a passage of radius \(R_0(f)\), then the incoming wave propagates
to the right in the sense of \eqref{rightp}.
More generally, suppose that \(\Omega_\varepsilon=\R^N\setminus K_\varepsilon\)
satisfies \eqref{eq:intro-geometry} for all sufficiently small
\(\varepsilon>0\), with \(M\) independent of \(\varepsilon\). 
Let \(K_0,K_1\subset S\) be closed. Assume that
for every sequence \(\varepsilon_j\downarrow0\) and every
convergent sequence \((x_j)\) with \(x_j\in K_{\varepsilon_j}\), 
it holds
\(\lim_{j\to\infty}x_j\in K_0\cup K_1.\)
If  \(K_0\) has locally
zero Sobolev \(2\)-capacity and \(K_1\) admits a passage of radius \(R_0(f)\), 
then the incoming wave in \(\Omega_\varepsilon\)
propagates to the right for all sufficiently small \(\varepsilon>0\).
\end{maintheorem}

For ignition reactions, it follows 
from \cref{lem:ball-seed,main:large-passage} that
the incoming wave propagates to the right if the wall admits
a passage of radius \(R\) with
\[
 R\ge\frac{1}{(1-3^{-1/N})\sqrt{\int_0^1 f(s)\dd s}}.
\]

We next ask when rightward propagation implies complete invasion.
For each \(y\in\R^{N-1}\), let
\[
 K_y=\{s\in[0,M]:(s,y)\in K\}.
\]
We assume that there exist
\(a\in[0,M]\) and \(Y>0\) such that, for every \(y\) with \(|y|>Y\), it holds
\begin{equation}\label{eq:fibres-intro}
  K_y=\varnothing
  \ \ \text{or}\ \ 
  K_y\text{ is a closed interval containing }a.
\end{equation}

\begin{maintheorem}\label{main:after-transmission}
Suppose the incoming wave propagates to the right. If \(N\le3\) or
\(K\) satisfies \eqref{eq:fibres-intro}, then complete invasion occurs in the sense of \eqref{complete}.
\end{maintheorem}
 Berestycki, Hamel and Matano
\cite[Theorem~9]{BHM} proved that rightward propagation implies
complete invasion if every nonempty section \(K_y\) is an interval
containing the same point \(a\). For ignition reactions,
\cref{main:after-transmission} shows that it suffices to impose this
condition for all sufficiently large \(|y|\). In dimensions two and
three, rightward propagation implies complete invasion for every wall
satisfying \eqref{eq:intro-geometry}.

If \(K\) is a smooth compact obstacle with connected exterior, a ball
of radius \(R_0(f)\) can pass around \(K\), and \(K_y=\varnothing\)
for all sufficiently large \(|y|\). Thus
\cref{main:large-passage,main:after-transmission} yield complete
invasion in every dimension \(N\ge2\). In the same exterior domains,
Jia, Wang and Bu \cite[Theorem~1.5]{JWB} proved complete invasion
for the entire solution approaching a time-periodic planar ignition
front as \(t\to-\infty\).

\begin{maintheorem}\label{main:side-chamber}
For every \(N\ge4\), there exists a smooth wall
\(K\subset[0,10]\times\R^{N-1}\) with connected complement \(\Om\)
such that the incoming wave propagates to the right without completely
invading \(\Om\). More precisely, its stationary limit \(v\) satisfies
\[
  \lim_{|x_1|\to\infty}\sup_{y\in\R^{N-1}}|1-v(x_1,y)|=0,
  \ \ 
  \lim_{r\to\infty}v(5,r,0,\ldots,0)=0.
\]
\end{maintheorem}

Even after a bistable front crosses the wall, Berestycki, Hamel
and Matano \cite[Theorem~10]{BHM} showed that a bounded chamber with
a sufficiently narrow entrance can prevent complete invasion.
However, for ignition reactions, \cref{main:after-transmission}
shows that such a chamber is completely invaded once the front
propagates to the right, provided that \eqref{eq:fibres-intro} holds.
In \cref{main:side-chamber}, the chamber is unbounded, and the stationary
profile tends to zero along a ray in it.

\begin{maintheorem}\label{thm:downstream-limit}
Assume \eqref{eq:intro-geometry}--\eqref{eq:intro-f} with \(N=3\).
Let \(v\) be the stationary limit of the incoming solution.
If there exists a constant \(\ell\) such that
\begin{equation}\label{eq:uniform-downstream-limit}
  \lim_{x_1\to+\infty}\sup_{y\in\R^2}|v(x_1,y)-\ell|=0,
\end{equation}
then \(\ell\in\{0,\theta,1\}\).
\end{maintheorem}
For a bistable reaction, Berestycki, Hamel and Matano
\cite[Theorem~2]{BHM} proved that the stationary profile converges
either to \(0\) or to \(1\) as \(x_1\to+\infty\), uniformly in \(y\).
By contrast, for ignition in \(\R^3\), \cref{thm:downstream-limit}
shows that if \(v(x_1,y)\) converges to a constant uniformly in \(y\)
as \(x_1\to+\infty\), then this constant belongs to \(\{0,\theta,1\}\).
Nevertheless, \cref{thm:downstream-limit} leaves open whether there
exists a wall in \(\R^3\) for which \(v(x_1,y)\to\theta\) uniformly in \(y\)
as \(x_1\to+\infty\).

To determine when \(v(x_1,y)\to 0\) uniformly in \(y\) as
\(x_1\to+\infty\), we consider a wall in \(\R^3\) with round openings
centered at the points of a nonempty set \(G\subset\R^2\).
Assume that
\begin{equation}\label{eq:bounded-outlet-sum}
  A=\sup_{q\in G}\sum_{p\in G\setminus\{q\}}\frac{1}{|p-q|}<\infty.
\end{equation}
For sufficiently small \(\eps\in(0,M)\), let \(\rho\) be the passage
radius defined in \eqref{eq:rounding-arc}--\eqref{eq:rounded-domain}
with \(a=b=\eps/8\). The corresponding domain is
\[
  \Om_G=(\R^3\setminus S)\cup
  \{(x_1,y)\in S:\dist(y,G)<\rho(x_1)\}.
\]
\begin{maintheorem}\label{prop:outlet-decay}
Fix a nonempty set \(G\subset\R^2\) satisfying
\eqref{eq:bounded-outlet-sum}. For each sufficiently small
\(\eps\in(0,M)\), let \(u\) be the incoming solution in \(\Om_G\)
and \(v\) its stationary limit. Then there exists \(H>0\) such that
\[
  u(t,M+s,y)\le\frac{\theta}{4},
  \ \  t\in\R,\ \  s\ge H,\ \  y\in\R^2.
\]
Moreover, for every fixed \(y\in\R^2\), \(v(M+s,y)\to0\) as \(s\to+\infty\).
This convergence is uniform in \(y\) if and only if
\begin{equation}\label{eq:uniform-outlet-tail}
  \lim_{R\to\infty}\sup_{q\in G}
  \sum_{\substack{p\in G\\ |p-q|\ge R}}\frac{1}{|p-q|}=0.
\end{equation}
If \eqref{eq:uniform-outlet-tail} fails, then
\[
  \inf_{s\ge H}\sup_{y\in\R^2}v(M+s,y)>0.
\]
In addition, there exists an infinite set \(G\subset\R^2\) satisfying
\eqref{eq:bounded-outlet-sum} for which
\eqref{eq:uniform-outlet-tail} fails.
\end{maintheorem}
For the wall in the last assertion, \(v(x_1,y)\to0\) as
\(x_1\to+\infty\) for each fixed \(y\), but not uniformly in \(y\).
Thus the bistable dichotomy of \cite[Theorem~2]{BHM} can fail for
ignition reactions. For every \(N\ge4\), the same behavior occurs in
\(\Om_G\times\R^{N-3}\), since the incoming solution is independent
of the added coordinates, as in \eqref{eq:blocking-product}.

The rest of the paper is organized as follows.
In Section~\ref{sec:incoming}, we prove \cref{main:exist} on the
existence, uniqueness and long-time behavior of the incoming solution.
In Section~\ref{sec:invasion}, we prove the complete invasion criterion
in \cref{main:invasion}. In Section~\ref{sec:blocking}, we prove the
blocking criterion in \cref{main:block} and derive
\cref{cor:periodic-blocking}. In Section~\ref{sec:large-passages},
we prove \cref{main:large-passage} for both a single wall and a family
of walls. In Section~\ref{sec:geometry-comparison}, we prove
\cref{main:after-transmission} and construct the wall in
\cref{main:side-chamber} for which rightward propagation occurs
without complete invasion. We conclude the section by proving
\cref{thm:downstream-limit,prop:outlet-decay} on downstream
convergence in dimension three.

\section{Construction of incoming entire solutions}\label{sec:incoming}
In this section, we prove \cref{main:exist}. The construction uses only the inclusion
\(K\subset\{x_1\ge0\}\). We extend \(f\) by zero outside \([0,1]\). This
extension is globally Lipschitz with constant \(\|f'\|_{L^\infty(0,1)}\).

For \(A>0\), set
\begin{equation*}
 \xi(t)=\frac{A}{c^2}e^{c^2t}.
\end{equation*}
Let
\begin{equation}\label{eq:wminus}
 w^-(t,x)=
 \begin{cases}
 \phi(x_1-ct+\xi(t))-\phi(-x_1-ct+\xi(t)),&x_1<0,\\
 0,&x_1\ge0,
 \end{cases}
\end{equation}
and
\begin{equation}\label{eq:wplus}
 w^+(t,x)=
 \begin{cases}
 \min\{1,\phi(x_1-ct-\xi(t))+\phi(-x_1-ct-\xi(t))\},&x_1<0,\\
 2\phi(-ct-\xi(t)),&x_1\ge0.
 \end{cases}
\end{equation}
We choose \(A\) large and restrict to \(t\le T\) for a sufficiently negative
\(T\). Both functions are spatially constant on \(x_1\ge0\), then the boundary
checks do not depend on the shape of the obstacle there.
Since
\(f'(1)<0\), choose \(\rho\in(0,(1-\theta)/2)\) such that
\[
 f'(s)\le \tfrac12 f'(1)<0,\ \ 1-2\rho\le s\le1.
\]
Since \(\phi'<0\)  and \(\{z:\theta/2\le\phi(z)\le1-\rho\}\) is
compact, we can choose \(A\ge1\) such that
\[
 A\min\{-\phi'(z):\theta/2\le\phi(z)\le1-\rho\}
 \ge2\|f'\|_\infty\theta.
\]
Since \(\xi(t)\to0\), \(\xi'(t)\to0\) and \(-ct-\xi(t)\to+\infty\)
as \(t\to-\infty\), then there is \(T<0\) so that, for all \(t\le T\), one has that 
\begin{align*}
 &-ct-\xi(t)>1,\ \ e^{c\xi(t)}\le2, \ \
 2\phi(-ct-\xi(t))\le\theta,\\
 &\theta e^{c^2t}\le\rho, \ \
 2\theta e^{c^2t}\le\theta/2, \ \
 c\xi'(t)\le\min\{\|f'\|_\infty,-f'(1)/2\}.
\end{align*}
It follows from the monotonicity of \(\phi\) that
\[
 0\le w^-(t,x)\le w^+(t,x)\le1,\ \ t\le T,\ x\in\overline{\Om}.
\]

\begin{lemma}\label{lem:early-barriers}
The functions \(w^-\) and \(w^+\) in \eqref{eq:wminus}--\eqref{eq:wplus}
are respectively a weak
subsolution and a weak supersolution of the problem
\eqref{eq:intro-pde} on \((-\infty,T]\times\Om\). Moreover, \(w^+\) is nondecreasing in time.
\end{lemma}
\begin{proof}
We prove that \(w^-\) is a weak subsolution of \eqref{eq:intro-pde}
on \((-\infty,T]\times\Om\). The verification that \(w^+\) is a weak
supersolution is similar.
For \(x_1<0\), it follows from
\eqref{eq:wave-cold-tail} that
\begin{equation}\label{eq:bminus}
 \phi(-x_1-ct+\xi(t))
 =\theta e^{cx_1+c^2t-c\xi(t)}\le\theta e^{c^2t},\ \ \phi'(-x_1-ct+\xi(t))=-c\phi(-x_1-ct+\xi(t)).
\end{equation}
After some calculations, one obtains 
\begin{equation}\label{eq:lower-residual}
 \begin{aligned}
 w^-_t-\Delta w^--f(w^-)
 &=\xi'(t)\bigl(\phi'(x_1-ct+\xi(t))+c\phi(-x_1-ct+\xi(t))\bigr)\\
 &\ \ +f(\phi(x_1-ct+\xi(t)))-f(w^-).
 \end{aligned}
\end{equation}
If \(\phi(x_1-ct+\xi(t))\le\theta\), then \(0\le w^-\le\theta\), so
\(f(w^-)=0\). By \eqref{eq:bminus}, one obtains that 
\[
 w^-_t-\Delta w^--f(w^-)=-c\xi'(t)w^-\le0.
\]
If \(\theta<\phi(x_1-ct+\xi(t))<1-\rho\), the choice of \(A\) yields
\(\xi'(t)\phi'(x_1-ct+\xi(t))\le-2\|f'\|_\infty\theta e^{c^2t}\).
Moreover, there holds
\[
 f(\phi(x_1-ct+\xi(t)))-f(w^-)
 \le\|f'\|_\infty\phi(-x_1-ct+\xi(t)).
\]
Since \(c\xi'(t)\le\|f'\|_\infty\), it then can be inferred from \eqref{eq:lower-residual} that
\[
 \begin{aligned}
 w^-_t-\Delta w^--f(w^-)
 &\le-2\|f'\|_\infty\theta e^{c^2t}
       +(c\xi'(t)+\|f'\|_\infty)\phi(-x_1-ct+\xi(t))\\
 &\le-2\|f'\|_\infty\theta e^{c^2t}+2\|f'\|_\infty\theta e^{c^2t}=0.
 \end{aligned}
\]
If \(\phi(x_1-ct+\xi(t))\ge1-\rho\), then by \(\theta e^{c^2t}\le\rho\)
one obetains that \(w^-\ge 1-\rho-\rho=1-2\rho\). Hence
\[
 \begin{aligned}
 f(\phi(x_1-ct+\xi(t)))-f(w^-)
 =\int_{w^-}^{\phi(x_1-ct+\xi(t))}f'(s)\dd s\le\tfrac12 f'(1)\phi(-x_1-ct+\xi(t)).
 \end{aligned}
\]
Using \(\phi'\le0\) and \(c\xi'(t)\le-f'(1)/2\), one arrives at
\[
 w^-_t-\Delta w^--f(w^-)
 \le\bigl(c\xi'(t)+\tfrac12 f'(1)\bigr)\phi(-x_1-ct+\xi(t))\le0.
\]
Moreover, for \(x_1>0\), it holds \(w^-=0\) and \(f(0)=0\). 
At each \((0,y)\in\Om\), \(w^-\) is continuous and
\[
 \lim_{x_1\to0^-}\partial_{x_1}w^-(t,x_1,y)
 =2\phi'(-ct+\xi(t))<0,\ \ 
 \lim_{x_1\to0^+}\partial_{x_1}w^-(t,x_1,y)=0.
\]
Thus the interface contribution to \(-\Delta w^-\) is nonpositive.

It remains to verify that \(\partial_\nu w^-\le0\) on \(\partial\Om\). 
On \(\partial\Om\cap\{x_1>0\}\), \(\partial_\nu w^-=0\).
On \(\partial\Om\cap\{x_1=0\}\), \(\nu=e_1\), so
\[
 \partial_\nu w^-=2\phi'(-ct+\xi(t))<0.
\]

Finally, since \(\phi'<0\) and \(-c-\xi'(t)<0\), each profile in
\eqref{eq:wplus} is increasing in \(t\). Taking the minimum with \(1\)
preserves monotonicity. Hence, for each \(x\in\overline{\Om}\),
\(w^+(t,x)\) is nondecreasing in \(t\) on \((-\infty,T]\).
\end{proof}

\begin{proof}[Proof of \cref{main:exist}]
For each integer \(n>-T\), let \(u_n\) solve
\begin{equation}\label{eq:incoming-approximants}
 \begin{cases}
  \partial_t u_n=\Delta u_n+f(u_n), &t>-n,\ x\in\Om,\\
  \partial_\nu u_n=0, &t>-n,\ x\in\partial\Om,\\
  \displaystyle u_n(-n,x)=\sup_{s\le -n}w^-(s,x), &x\in\overline{\Om}.
 \end{cases}
\end{equation}
By Quittner and Souplet \cite[Remark~51.11]{QS} and the Lipschitz continuity of \(f\),
problem \eqref{eq:incoming-approximants} has a unique global solution.
By comparison with \(0\) and \(1\), we have \(0\le u_n(t,x)\le1\) for
\(t\ge-n\) and \(x\in\overline{\Om}\).
Fix \(\tau\ge0\). Since the problem is autonomous and \(t-\tau\le T\)
for \(t\le T\), \cref{lem:early-barriers} implies that
\(w^-(t-\tau,x)\) is a subsolution on \((-n,T]\times\Om\).
At \(t=-n\), from the definition of \(u_n\), there holds
\( w^-(-n-\tau,x)\le\sup_{s\le-n}w^-(s,x)=u_n(-n,x)\) for all \(x\in\overline{\Om}\).
It then follows from the comparison principle that 
\(w^-(t-\tau,x)\le u_n(t,x)\) for all \(-n\le t\le T\) and \(x\in\overline{\Om}\).
Also, for \(s\le-n\) and \(x\in\overline{\Om}\),
\(w^-(s,x)\le w^+(s,x)\le w^+(-n,x)\). Thus \(u_n(-n,x)\le w^+(-n,x)\).
\cref{lem:early-barriers} and the comparison principle imply that
\begin{equation}\label{eq:incoming-barrier-bounds}
 w^-(t,x)\le \sup_{s\le t}w^-(s,x)\le u_n(t,x)\le w^+(t,x),
 \ \ -n\le t\le T,\ x\in\overline{\Om}.
\end{equation}
Fix \(0<h\le T+n\).
At \(t=-n+h\), it can be inferred from the lower bound in \eqref{eq:incoming-barrier-bounds} 
that \(u_n(-n+h,\cdot)\ge u_n(-n,\cdot)\)
on \(\overline{\Om}\).  By the comparison principle on \([-n,\infty)\), one gets  
\(u_n(t+h,x)\ge u_n(t,x)\) for \(t\ge-n\) and \(x\in\overline{\Om}\).
For \(t>-n\), \(\partial_t u_n\) is continuous up to \(\partial\Om\) by parabolic boundary regularity.
Letting \(h\downarrow0\) therefore gives
\(\partial_t u_n(t,x)\ge0\) for \(t>-n\) and \(x\in\overline{\Om}\).
Applying \eqref{eq:incoming-barrier-bounds} to \(u_{n+1}\) at \(t=-n\), we find 
\[
 u_{n+1}(-n,x)\ge\sup_{s\le-n}w^-(s,x)=u_n(-n,x),\ \  x\in\overline{\Om}.
\]
By the comparison principle, \(u_{n+1}\ge u_n\) for \(t\ge-n\) and \(x\in\overline{\Om}\).
For each fixed \(t\in\R\), this holds for all sufficiently large \(n\). Define
\[
 u(t,x)=\lim_{n\to\infty}u_n(t,x),\ \ (t,x)\in\R\times\overline{\Om}.
\]
For fixed \(t\in\R\) and \(h>0\), we have \(-n\le t\) and \(h\le T+n\) for all
sufficiently large \(n\). It then follows from 
\(u_n(t+h,x)\ge u_n(t,x)\) that
\(u(t+h,x)\ge u(t,x)\) for every \(x\in\overline{\Om}\).
By \cite[Theorems~4.9 and~4.31]{Lieberman}, \(u\) solves \eqref{eq:intro-pde}.
As above, letting \(h\downarrow0\), one arrives at  \(u_t(t,x)\ge0\) for
\(t\in\R\) and \(x\in\overline{\Om}\).
For each fixed \(t\le T\), letting \(n\to\infty\) in \eqref{eq:incoming-barrier-bounds},
it infers that \(w^-(t,x)\le u(t,x)\le w^+(t,x)\) for all \(x\in\overline{\Om}\).
By \eqref{eq:wave-cold-tail} and \eqref{eq:wminus}--\eqref{eq:wplus}, one has 
\begin{equation}\label{eq:incoming-approx-error}
 \sup_{x\in\Om}|u(t,x)-\phi(x_1-ct)|
 \le \|\phi'\|_\infty\xi(t)+4\theta e^{c^2t}
 \le C e^{c^2t},\ \ t\le T.
\end{equation}
Thus \(u\) satisfies \eqref{eq:intro-incoming}. The strong maximum
principle and the boundary point lemma imply \(0<u<1\) on \(\R\times\overline{\Om}\).

Let \(w\) be another incoming
solution and fix \(h>0\). Choose \(L>0\) such that
\[
 \phi(-L)>1-\rho,\ \  \phi(L-ch)<\theta/2.
\]
Since \(\phi\) is strictly decreasing,
\[
 \min_{|z|\le L}\bigl(\phi(z-ch)-\phi(z)\bigr)>0.
\]
Choose \(0<\varepsilon<\min\{\rho,\theta/2\}\) such that
\[
 2\varepsilon<\min_{|z|\le L}\bigl(\phi(z-ch)-\phi(z)\bigr).
\]
By \eqref{eq:intro-incoming}, there exists \(T_h<0\) such that, for
\(t\le T_h\) and \(x\in\overline{\Om}\), with \(z=x_1-ct\), we have
\[
 |u(t,x)-\phi(z)|<\varepsilon,\ \ 
 |w(t+h,x)-\phi(z-ch)|<\varepsilon.
\]
If \(z<-L\), both \(u(t,x)\) and \(w(t+h,x)\) are greater than
\(\phi(-L)-\varepsilon>1-2\rho\). If \(|z|\le L\), then
\[
 u(t,x)<\phi(z)+\varepsilon
 <\phi(z-ch)-\varepsilon<w(t+h,x).
\]
If \(z>L\), both \(u(t,x)\) and \(w(t+h,x)\) are less than
\(\phi(L-ch)+\varepsilon<\theta\).

We claim that \(u(t,x)\le w(t+h,x)\) for \(t\le T_h\) and
\(x\in\overline{\Om}\). Fix such a time \(t\) and let \(\varepsilon>0\).
Since \(\phi(x_1-cs)\le\phi(x_1-c(s+h))\), 
for some sufficiently negative \(s<t\), the incoming condition
\eqref{eq:intro-incoming} implies that
\[
 u(s,x)\le w(s+h,x)+\varepsilon,\ \  x\in\overline{\Om}.
\]
We show that this inequality persists on \([s,t]\). 
 At every point \((\tau,x)\in(s,t]\times\Om\) where \(u(\tau,x)>w(\tau+h,x)+\varepsilon\), 
the preceding estimates yield that \(|x_1-c\tau|>L\).
Since \(f\) is decreasing in \([1-2\rho,1]\) and vanishes in \([0,\theta]\), 
then one has 
\[
 (\partial_\tau-\Delta)
 \bigl(u(\tau,x)-w(\tau+h,x)-\varepsilon\bigr)
 =f(u(\tau,x))-f(w(\tau+h,x))\le0.
\]
The difference is nonpositive at \(\tau=s\) and has zero normal
derivative on \(\partial\Om\). It can be inferred from the comparison principle that
\[
 u(\tau,x)\le w(\tau+h,x)+\varepsilon,
 \ \  s\le\tau\le t,\ x\in\overline{\Om}\ \text{with \(|x_1-c\tau|>L\)}.
\]
Hence 
\[
 u(\tau,x)\le w(\tau+h,x)+\varepsilon,
 \ \  s\le\tau\le t,\ x\in\overline{\Om}.
\]
Letting \(\varepsilon\downarrow0\),
we obtain \(u(t,x)\le w(t+h,x)\) for \(t\le T_h\) and \(x\in\overline{\Om}\).
In particular, \(u(T_h,\cdot)\le w(T_h+h,\cdot)\). It then follows from the comparison
principle that \(u(t,x)\le w(t+h,x)\) also
for \(t\ge T_h\) and \(x\in\overline{\Om}\). Thus, for each fixed
\((t,x)\in\R\times\overline{\Om}\), letting \(h\downarrow0\)
gives \(u(t,x)\le w(t,x)\). Reversing the roles of \(u\) and \(w\), we obtain  
\(w(t,x)\le u(t,x)\) fro \((t,x)\in\R\times\overline{\Om}\), hence \(u=w\).

Since \(u\) is nondecreasing in \(t\) and \(0<u<1\), the limit \(v(x)=\lim_{t\to+\infty}u(t,x)\)
exists for each \(x\in\overline{\Om}\) and \(0<v\le1\). Also \(u(t,\cdot)\to v\) locally uniformly on \(\overline{\Om}\) and \(v\)
solves \eqref{eq:intro-stationary}. For \(x_1\le 2cT<0\), take \(t=x_1/(2c)\)
in \eqref{eq:incoming-approx-error}. Since \(u(t,\cdot)\le v\), we obtain
\[
 0\le\sup_{y\in\R^{N-1}}(1-v(x_1,y))
 \le 1-\phi(x_1/2)+C e^{cx_1/2}\longrightarrow0,\ \  x_1\to-\infty.
\]
Finally, let \(\eta\) be a transverse period of \(K\), that is \(K+(0,\eta)=K\). Since
\(\Omega+(0,\eta)=\Omega\), the translated function \(u(t,x_1,y+\eta)\)
satisfies the same equation in \(\Omega\) and the same Neumann condition on \(\partial\Omega\).
It also satisfies \eqref{eq:intro-incoming}, since the incoming planar
wave \(\phi(x_1-ct)\) is independent of \(y\). By uniqueness,
\[
 u(t,x_1,y+\eta)=u(t,x_1,y),\ \  t\in\R,\ \  (x_1,y)\in\overline{\Om}.
\]
Letting \(t\to+\infty\), we get \(v(x_1,y+\eta)=v(x_1,y)\) for \((x_1,y)\in\overline{\Om}\).
This completes the proof.
\end{proof}

\section{Complete invasion and the number of transverse periods}\label{sec:invasion}
Let \(\Lambda\) be the lattice in \eqref{eq:wall-periodicity} and set
\(d=N-r\). Choose orthonormal transverse coordinates so that the last
\(r\) coordinate directions span \(\operatorname{span}_{\R}\Lambda\).
Then \(X=(x_1,\ldots,x_d)\) is unchanged by translations in \(\Lambda\).
The complete invasion result in
\cref{main:invasion} follows from the stationary equation on the
quotient \(\Om/\Lambda\).

\begin{lemma}\label{prop:effective-positive}
Suppose \(N-r\le2\). Let \(v\) be any \(\Lambda\)-periodic solution of
\eqref{eq:intro-stationary} with \(0\le v\le1\). Then \(v\) is constant.
If \(v>\theta\) at some point of \(\Om\), then \(v\equiv1\).
\end{lemma}
\begin{proof}
We use the cutoff argument of Grigor'yan \cite[Theorem~5.1]{Grigoryan}.
Let \(D=\Om/\Lambda\), and let \(\eta:\overline D\to[0,1]\) be any
Lipschitz function with compact support. Multiplying \(-\Delta v=f(v)\)
by \((1-v)\eta^2\) and integrating by parts, we obtain
\[
 \int_D \eta^2|\nabla v|^2
 +\int_D f(v)(1-v)\eta^2 =2\int_D \eta(1-v)\nabla v\cdot\nabla\eta
\le \tfrac12\int_D\eta^2|\nabla v|^2+2\int_D|\nabla\eta|^2.
\]
Since \(f(v)(1-v)\ge0\), it follows that
\(\int_D\eta^2|\nabla v|^2\le4\int_D|\nabla\eta|^2\).
For \(R>1\), take \(\eta(x)=\eta_R(X)\), where
\begin{equation}\label{eq:log-cutoff}
 \eta_R(X)=
 \begin{cases}
  1,& |X|\le R,\\
  \log(R^2/|X|)/\log R,& R<|X|<R^2,\\
  0,& |X|\ge R^2.
 \end{cases}
\end{equation}
On \(R<|X|<R^2\), we have \(\nabla_X\eta_R(X)=-X/(|X|^2\log R)\).
Let \(|\mathbb S^{d-1}|\) denote the \((d-1)\)-dimensional measure of the
unit sphere in \(\R^d\). In particular, \(|\mathbb S^0|=2\) and
\(|\mathbb S^1|=2\pi\).
Integrating in polar coordinates with \(s=|X|\) and using
\(s^{d-3}\le s^{-1}\) for \(s\ge1\) and \(d\le2\), we obtain
\begin{equation}\label{eq:log-energy}
 \int_{\R^d}|\nabla_X\eta_R|^2\,\dd X
 =\frac{|\mathbb S^{d-1}|}{(\log R)^2}\int_R^{R^2}s^{d-3}\dd s
 \le\frac{2\pi}{\log R},\ \  d=1,2.
\end{equation}
Since \(D\subset\R^d\times(\R^r/\Lambda)\), then
\[
 \int_{D\cap\{|X|\le R\}}|\nabla v|^2
 \le4\int_D|\nabla\eta|^2
 \le\frac{8\pi|\R^r/\Lambda|}{\log R}\longrightarrow0,\ \  R\to\infty,
\]
where \(|\R^r/\Lambda|\) is the volume of a period cell, taken to be
one if \(r=0\). Thus \(\nabla v=0\) in \(D\).
Since \(D\) is connected, \(v\equiv C\) for some \(C\in[0,1]\). Substituting
\(v\equiv C\) into \(-\Delta v=f(v)\), one infers \(f(C)=0\). If \(v>\theta\) at
some point, then \(C>\theta\). Since \(f>0\) on \((\theta,1)\), it follows
that \(C=1\). The proof is complete.
\end{proof}

\begin{proof}[Proof of \cref{main:invasion}]
Suppose \(N-r\le2\). By \cref{main:exist}, \(v\) is a \(\Lambda\)-periodic
solution of \eqref{eq:intro-stationary}, and \(v(x_1,y)\to1\) as
\(x_1\to-\infty\) uniformly in \(y\). Hence there exists \(A_0>0\) such that
\[
  v(x_1,y)>\frac{1+\theta}{2}>\theta,\ \ 
  x_1<-A_0,\ \  y\in\R^{N-1}.
\]
It follows from \cref{prop:effective-positive} that \(v\equiv1\) in \(\Om\).

Now let \(U\) be the solution with initial datum \(u_0\) as in
\cref{main:invasion}. Choose \(A>0\) and \(\eta\) such that
\[
 \theta<\eta<\inf_{x_1\le-A,\,y\in\R^{N-1}}u_0(x_1,y).
\]
Set \(F(s)=\int_0^s f(\sigma)\dd\sigma\), and let \(q\) solve
\(q''+f(q)=0\) with \(q(0)=\eta\) and \(q'(0)=0\).
Multiplying the equation by \(q'\) and integrating from \(0\) to \(s\), one deduces that
\[
  \frac12(q'(s))^2+F(q(s))
  =\frac12(q'(0))^2+F(q(0))=F(\eta).
\]
Since \(q'(0)=0\) and \(q''(0)=-f(\eta)<0\), we have \(q'(s)<0\) for
all sufficiently small \(s>0\). Choose \(s_0>0\) such that \(q(s_0)>0\) and \(q'(s_0)<0\).
As long as \(q\) remains positive, \(q''=-f(q)\le0\), and hence
\[
 q(s)\le q(s_0)+q'(s_0)(s-s_0),\ \  s\ge s_0.
\]
Thus \(q\) reaches zero no later than \(s_0+q(s_0)/(-q'(s_0))\). 
Denote its first positive zero by \(b\).
Since \(q'<0\) on \((0,b)\), then one has 
\[
  q'(s)=-\sqrt{2\bigl(F(\eta)-F(q(s))\bigr)},\ \  0<s<b.
\]
Using \(q(0)=\eta\), we obtain
\[
  s=\int_{q(s)}^\eta
  \frac{\dd\sigma}{\sqrt{2\bigl(F(\eta)-F(\sigma)\bigr)}},
  \ \  0<s<b.
\]
Letting \(s\uparrow b\) and using \(q(b)=0\), we find
\[
  b=\int_0^\eta
  \frac{\dd\sigma}{\sqrt{2\bigl(F(\eta)-F(\sigma)\bigr)}}.
\]
The integral is finite since
\(F(\eta)-F(\sigma)\sim f(\eta)(\eta-\sigma)\) as \(\sigma\uparrow\eta\)
and \(f(\eta)>0\).
Extend \(q\) to \(\R\) by setting \(q(s)=\eta\) for \(s<0\) and \(q(s)=0\)
for \(s>b\). At \(s=0\), the one-sided derivatives agree:
\[
  q'(0^-)=q'(0^+)=0.
\]
At \(s=b\), it derives from the energy identity and \(q(b)=0\) that
\[
  q'(b^-)=-\sqrt{2F(\eta)},\ \  q'(b^+)=0.
\]
Hence, in the sense of distributions on \(\R\), it
\[
  q''+f(q)
  = f(\eta)\mathbf{1}_{(-\infty,0)}
    +\sqrt{2F(\eta)}\,\delta_b \ge 0,
\]
where \(\delta_b\) denotes the Dirac mass at \(b\).
Since \(q(s)=0\) for \(s\ge b\), the translate \(q(x_1+A+b)\) vanishes
for \(x_1\ge -A\). The half-space \(\{x_1\geq-A\}\) contains \(K\), so
\(\partial_\nu q(x_1+A+b)=0\) on \(\partial\Om\). Moreover,
\[
  0\le q(x_1+A+b)\le\eta<u_0(x),\ \  x_1<-A,
\]
while \(q(x_1+A+b)=0\le u_0(x)\) for \(x_1\ge -A\).
Thus \(q(x_1+A+b)\) is a stationary subsolution below \(u_0\) in \(\Om\).
 
As in the proof of \cite[Theorem~1]{DR}, we start the evolution
from a stationary subsolution. Let \(Z\) solve \eqref{eq:intro-pde}
with \(Z(0,x)=q(x_1+A+b)\).
Since \(q(x_1+A+b)\) is a stationary subsolution and \(1\) is a constant
solution, it can be inferred from the comparison principle that
\[
  Z(0,x)=q(x_1+A+b)\le Z(h,x)\le1,
  \ \  h\ge0,\ \  x\in\Om.
\]
Fix \(h\ge0\). Since  \(f\) is independent of \(t\), then \(Z(t,x)\) and
\(Z(t+h,x)\) satisfy the same equation and boundary condition.
Applying the comparison principle again yields
\[
  Z(t,x)\le Z(t+h,x),\ \  t\ge0,\ \  x\in\Om.
\]
Thus \(Z\) is nondecreasing in time.
Hence \(V(x)=\lim_{t\to\infty}Z(t,x)\) locally uniformly on \(\overline\Om\), and \(V\)
solves \eqref{eq:intro-stationary}. For each \(\lambda\in\Lambda\),
the wall is invariant under translation by \(\lambda\), and the initial
datum \(q(x_1+A+b)\) depends only on \(x_1\). By uniqueness, \(Z\) is
\(\Lambda\)-periodic, and so is \(V\). 

Since \(q(s)=\eta\) for \(s\le0\), then there holds
\(V(x)\ge Z(0,x)=\eta>\theta\) for \(x_1\le -A-b\).
As \(N-r\le2\), \cref{prop:effective-positive} yields \(V\equiv1\).
Finally, by \(Z(0,\cdot)\le u_0\le1\), the comparison principle implies that
\(Z(t,\cdot)\le U(t,\cdot)\le1\) for all \(t\ge0\). Hence, for every
compact set \(E\subset\overline\Om\), one arrives at
\[
  0\le\sup_{x\in E}(1-U(t,x))
  \le\sup_{x\in E}(1-Z(t,x))\longrightarrow0,
  \ \  t\to\infty.
\]
This completes the proof.
\end{proof}

\section{Blocking by small openings}\label{sec:blocking}
In this section we prove \cref{main:block} and \cref{cor:periodic-blocking}.
We first construct a stationary supersolution for a wall with finitely
many outlets.
Let \(N\ge3\) and \(0<p<N-2\). For \(1\le j\le m\), let
\(y_j\in\R^{N-1}\), \(\eps_j>0\), and \(P_j=(M,y_j)\). Assume that
\begin{equation}\label{eq:finite-outlets}
 O\subset\bigcup_{j=1}^m B'_{\eps_j/2}(y_j),
 \ \ 
 \sum_{j=1}^m\eps_j^p\le\eps_*^p,
\end{equation}
where \(\eps_*\) is given by \eqref{eq:main-epsilon}.
Assume also that the right face is flat outside these balls:
for every \(q=(M,y)\) with \(y\notin\bigcup_{j=1}^m B'_{\eps_j/2}(y_j)\),
there exists \(\eta>0\) such that \eqref{eq:flat-right-face} holds.
Set
\[
 H(x)=\sum_{j=1}^m
 \left(\frac{\eps_j}{\max\{\eps_j,|x-P_j|\}}\right)^p.
\]

\begin{lemma}\label{lem:blocking-barrier}
For every \(0\le\delta\le\theta/2\),
the function
\[
 W_\delta(x)=
 \begin{cases}
  1, & x_1<M,\\
  \delta+(1-\delta)\min\{1,H(x)\}, & x_1\ge M,
 \end{cases}
 \ \  x\in\overline{\Om}
\]
is a weak supersolution of \eqref{eq:intro-stationary}.
Moreover, the incoming solution \(u\) satisfies
\begin{equation}\label{eq:finite-barrier-bound}
 u(t,x)\le\min\{1,H(x)\},\ \  t\in\R,\ \  x_1>M.
\end{equation}
\end{lemma}
\begin{proof}
Fix \(j\) and write \(r_j=|x-P_j|\). For \(r_j>\eps_j\), the \(j\)th term
of \(H\) is \(h_j(r_j)=(\eps_j/r_j)^p\). After some calculations, one has 
\[
  h_j'(r_j)=-p\eps_j^p r_j^{-p-1},\ \ 
  h_j''(r_j)=p(p+1)\eps_j^p r_j^{-p-2}.
\]
Hence
\[ -\Delta_x h_j(r_j)
=-h_j''(r_j)-\frac{N-1}{r_j}h_j'(r_j)=p(N-2-p)\eps_j^p r_j^{-p-2}>0
\]
due to \(0<p<N-2\). Since \(h_j=1\) for \(r_j\le\eps_j\), its gradient vanishes inside the
ball. On the boundary of the exterior region \(\{r_j>\eps_j\}\), the
outward normal points toward \(P_j\), so
\[
  \partial_\nu h_j=-h_j'(\eps_j^+)=\frac{p}{\eps_j}.
\]
Integrating by parts over \(\{r_j>\eps_j\}\), for every
nonnegative \(\psi\in C_c^\infty(\R^N)\), one obtains that
\[
  \int_{\R^N}\nabla h_j\cdot\nabla\psi\,\dd x
  =p(N-2-p)\eps_j^p
    \int_{\{r_j>\eps_j\}}r_j^{-p-2}\psi\,\dd x
   +\frac{p}{\eps_j}\int_{\{r_j=\eps_j\}}\psi\,\dd S
  \ge0.
\]
Thus \(H=\sum_j h_j\) is superharmonic. The minimum of two
superharmonic functions is superharmonic, so
\(-\Delta\min\{1,H\}\) is a nonnegative measure. On the open set
\(\{H<1\}\), this measure agrees with \(-\Delta H\). Hence
\begin{equation}\label{eq:truncation}
  -\Delta\min\{1,H\}
  \ge \mathbf{1}_{\{H<1\}}(-\Delta H)
\end{equation}
in the sense of distributions.
Suppose \(x_1>M\) and \(\theta<W_\delta(x)<1\). Then \(H(x)<1\), so
\(r_j>\eps_j\) for every \(j\) owing to \(h_j=1\) on \(\{r_j\le\eps_j\}\).
To bound \(-\Delta H\) from below in terms of \(H\), we write
\[
  \eps_j^p r_j^{-p}
  =(\eps_j^p)^{2/(p+2)}
   (\eps_j^p r_j^{-p-2})^{p/(p+2)}.
\]
Summing over \(j\) and applying H\"older's inequality with exponents
\((p+2)/2\) and \((p+2)/p\), we obtain
\[
  H(x)\le
  \left(\sum_{j=1}^m\eps_j^p\right)^{2/(p+2)}
  \left(\sum_{j=1}^m\eps_j^p r_j^{-p-2}\right)^{p/(p+2)}.
\]
Raising both sides to the power \((p+2)/p\) and using the formula
for \(-\Delta h_j\) gives
\[
  -\Delta H(x)
  =p(N-2-p)\sum_{j=1}^m\eps_j^p r_j^{-p-2}
  \ge
  \frac{p(N-2-p)\,H(x)^{1+2/p}}
       {\bigl(\sum_{j=1}^m\eps_j^p\bigr)^{2/p}}.
\]
On \(\{\theta<W_\delta<1\}\cap\{x_1>M\}\), we have
\(W_\delta=\delta+(1-\delta)H\). Since \(0<\delta\le\theta/2\),
\[
  H=\frac{W_\delta-\delta}{1-\delta}
  >\frac{\theta-\delta}{1-\delta}\ge\frac{\theta}{2},
  \ \  1-\delta\ge1-\frac{\theta}{2}.
\]
By \eqref{eq:finite-outlets}, one has
\((\sum_{j=1}^m\eps_j^p)^{2/p}\le\eps_*^2\). It then follows from the preceding
estimate for \(-\Delta H\) and \eqref{eq:main-epsilon} that
\[
\begin{aligned}
  -\Delta W_\delta
  =(1-\delta)(-\Delta H)\ge
  \frac{p(N-2-p)(1-\theta/2)(\theta/2)^{1+2/p}}{\eps_*^2}
  =\max_{[0,1]}f
  \ge f(W_\delta).
\end{aligned}
\]
At points of \(\{x_1>M\}\) where \(W_\delta\le\theta\) or \(W_\delta=1\),
we have \(f(W_\delta)=0\). By the truncation inequality \eqref{eq:truncation},
it holds \(-\Delta W_\delta\ge0\) weakly in
\(\{x_1>M\}\). This together with the
above estimate on \(\{\theta<W_\delta<1\}\) yield
\[
 -\Delta W_\delta\ge f(W_\delta)
 \ \ \text{weakly in }\{x_1>M\}.
\]

Let \(q=(M,y)\). If \(|y-y_j|\le\eps_j/2\), then for every \(x\in B_{\eps_j/2}(q)\),
\(r_j(x)\le |x-q|+|y-y_j|<\eps_j\). Thus \(h_j=1\) and \(H\ge1\) in \(B_{\eps_j/2}(q)\). 
By the definition of
\(W_\delta\), we have \(W_\delta=1\) in \(B_{\eps_j/2}(q)\cap\Om\).
If \(|y-y_j|>\eps_j/2\) for every \(j\), then
\(y\notin\bigcup_{j=1}^m B'_{\eps_j/2}(y_j)\). Hence, by
\eqref{eq:flat-right-face}, there exists \(\eta>0\) such that
\[
 B_\eta(q)\cap\Om=B_\eta(q)\cap\{x_1>M\}.
\]

Since
\(r_j^2=(x_1-M)^2+|y-y_j|^2\),
then for every \(s\in\R\),
\(r_j(M+s,y)=r_j(M-s,y)\).
Since \(h_j\) depends only on the distance to \(P_j=(M,y_j)\), we have
\( h_j(M+s,y)=h_j(M-s,y)\) for \(s\in\R\) and \(y\in\R^{N-1}\),
and therefore also for \(H\) and \(\delta+(1-\delta)\min\{1,H\}\).
The even extension of \(W_\delta\) to \(B_\eta(q)\) is
\(\widetilde W=\delta+(1-\delta)\min\{1,H\}\). By the preceding
estimates for \(H\), it satisfies \(-\Delta\widetilde W\ge f(\widetilde W)\)
weakly in \(B_\eta(q)\). For any nonnegative
\(\psi\in C_c^\infty(\overline{\Om})\) with support in \(B_\eta(q)\),
let \(\widetilde\psi\) be its even extension across \(x_1=M\).
Testing with \(\widetilde\psi\) and using symmetry, we obtain
\[
 2\int_{B_\eta(q)\cap\Om}
 \bigl(\nabla W_\delta\cdot\nabla\psi-f(W_\delta)\psi\bigr)\,\dd x
 =
 \int_{B_\eta(q)}
 \bigl(\nabla\widetilde W\cdot\nabla\widetilde\psi
       -f(\widetilde W)\widetilde\psi\bigr)\,\dd x
 \ge0.
\]
For \(x_1<M\), we have \(W_\delta=1\) and \(f(W_\delta)=0\).
Combining this with the supersolution inequality in \(\{x_1>M\}\)
and the preceding local estimates on \(\{x_1=M\}\), we obtain that
\[
 \int_\Om \nabla W_\delta\cdot\nabla\psi\,\dd x
 \ge \int_\Om f(W_\delta)\psi\,\dd x,
 \ \  0\le\psi\in C_c^\infty(\overline{\Om}).
\]

Fix \(t\in\R\) and \(0<\delta\le\theta/2\). Since \(\phi\) is decreasing
and \(\phi(+\infty)=0\), it then can be deduced from 
\eqref{eq:intro-incoming} that
\[
  \sup_{x\in\Om,\,x_1\ge M}u(s,x)
  \le \sup_{x\in\Om}|u(s,x)-\phi(x_1-cs)|+\phi(M-cs)
  \longrightarrow0,\ \  s\to-\infty.
\]
Choose \(s<t\) so that \(u(s,x)\le\delta\) for all \(x\in\Om\) with
\(x_1\ge M\). Then \(u(s,x)\le W_\delta(x)\) for all \(x\in\Om\) due to
\(W_\delta=1\) for \(x_1<M\) and \(W_\delta\ge\delta\) for \(x_1\ge M\).
As \(W_\delta\) is a weak stationary supersolution, it then follows 
from the comparison principle that \(u(\tau,\cdot)\le W_\delta\) for
\(s\le\tau\le t\) and \( x\in\overline{\Om}\).
In particular,
\[
  u(t,x)\le\delta+(1-\delta)\min\{1,H(x)\},\ \  x_1>M.
\]
Letting \(\delta\downarrow0\) yields \eqref{eq:finite-barrier-bound}.
\end{proof}

\begin{lemma}\label{thm:harmonic-tail}
Let \(N\ge3\) and \(P=(M,0)\). Assume that there exists \(R_0>0\) such that, for every \(q=(M,y)\)
with \(|y|>R_0\), \eqref{eq:flat-right-face} holds for some \(\eta>0\).
Let \(v>0\) solve \eqref{eq:intro-stationary}
and suppose that \(v(P+X)\to0\) as \(|X|\to\infty\), uniformly for
\(X_1\ge0\). Let \(h\) be the Kelvin transform of the even reflection
\(Z(X)=v(M+|X_1|,X')\). Then \(h\) extends harmonically across \(0\),
\(h(0)>0\), \(\partial_{z_1}h(0)=0\), and
\[
 v(P+X)=h(0)|X|^{2-N}+(\nabla h(0)\cdot X)|X|^{-N}+O(|X|^{-N})
\]
as \(|X|\to\infty\), uniformly for \(X_1\ge0\). Moreover, for every
sufficiently large \(R\),
\begin{equation}\label{eq:tail-flux}
 -\int_{\{X_1>0,\ |X|=R\}}\partial_r v(P+X)\,\dd S
 =\frac{(N-2)|\mathbb S^{N-1}|}{2}\,h(0),
\end{equation}
where \(\partial_r v(P+X)=\nabla v(P+X)\cdot X/|X|\).
\end{lemma}
\begin{proof}
Even if it means increasing \(R_0>0\), one has that \(v(P+X)<\theta\) for \(X_1\ge0\) and \(|X|>R_0\),
and that \eqref{eq:flat-right-face} holds. Since \(f(v)=0\) below \(\theta\), 
then \(\Delta v(P+X)=0\) for \(X_1\ge0\) and \(|X|>R_0\).
At each \((M,X')\) with \(|X'|>R_0\), the outward normal is \(-e_1\),
it follows from the Neumann condition that \(\partial_{x_1}v(M,X')=0\).
By even reflection across \(X_1=0\), the function
\[
 Z(X)=v(M+|X_1|,X')
\]
is positive and harmonic in \(\{X\in\R^N:|X|>R_0\}\).
Since \(N\ge3\) and
\(Z(X)\to0\) as \(|X|\to\infty\), then by \cite[Theorem~4.8]{ABR}
the Kelvin transform
\[
  h(z)=|z|^{2-N}Z\!\left(\frac{z}{|z|^2}\right),
  \ \  0<|z|<1/R_0,
\]
extends harmonically across \(0\).
For any \(0<\rho<1/R_0\), the
mean-value formula implies
\[
  h(0)=\frac{1}{|\partial B_\rho|}
    \int_{\partial B_\rho}h(z)\,\dd S>0.
\]
Since \(Z\) is even in \(X_1\), hence \(h\) is even in \(z_1\),
we also have \(\partial_{z_1}h(0)=0\).

Write \(X=r\omega\),  where \(r=|X|>R_0\) and \(\omega=X/r\).
Taking \(z=\omega/r\) in the definition of \(h\), we obtain
\( h(\omega/r)=r^{N-2}Z(r\omega).\)
For \(\omega_1\ge0\), we have \(Z(r\omega)=v(P+r\omega)\). Hence
\begin{equation}\label{eq:kelvin-radial}
 v(P+r\omega)=r^{2-N}h(\omega/r).
\end{equation}
Since \(h\) is smooth near \(0\), Then by Taylor's formula one arrives at
\[
  h(\omega/r)=h(0)+r^{-1}\nabla h(0)\cdot\omega+O(r^{-2}),\ \ 
  \nabla h(\omega/r)=\nabla h(0)+O(r^{-1})
\]
uniformly in \(\omega\in\mathbb S^{N-1}\) for \(r\) large enough. Hence
\[
  v(P+X)=h(0)|X|^{2-N}+(\nabla h(0)\cdot X)|X|^{-N}+O(|X|^{-N}).
\]
Differentiating \eqref{eq:kelvin-radial} with respect to \(r\)
at fixed \(\omega\), we obtain
\[
\begin{aligned}
  \partial_r v(P+r\omega)
  &=(2-N)r^{1-N}h(\omega/r)
    -r^{-N}\nabla h(\omega/r)\cdot\omega\\
  &=(2-N)h(0)r^{1-N}+O(r^{-N})
\end{aligned}
\]
uniformly for \(\omega_1\ge0\) and \(r\) large enough.

Let \(S_R^+=\{X:X_1>0,\ |X|=R\}\). Fix \(R>R_0\) and let \(L>R\).
Since \(R>R_0\), the function \(X\mapsto v(P+X)\) is harmonic in
\(\{X_1>0,\ R<|X|<L\}\) and satisfies the homogeneous Neumann condition
on \(\{X_1=0,\ R<|X|<L\}\).  
It then follows from the divergence theorem that
\[
  0=\int_{\{X_1>0,\,R<|X|<L\}}\Delta v(P+X)\,\dd X
   =\int_{S_L^+}\partial_r v(P+X)\,\dd S
    -\int_{S_R^+}\partial_r v(P+X)\,\dd S.
\]
Using the uniform estimate for \(\partial_r v\) on \(S_L^+\) and
\(|S_L^+|=\tfrac12|\mathbb S^{N-1}|L^{N-1}\), we obtain
\[
\begin{aligned}
  -\int_{S_R^+}\partial_r v(P+X)\,\dd S
  &=-\int_{S_L^+}\partial_r v(P+X)\,\dd S\\
  &=(N-2)h(0)L^{1-N}|S_L^+|+O(L^{-N}|S_L^+|)\\
  &=\frac{(N-2)|\mathbb S^{N-1}|}{2}\,h(0)+O(L^{-1}).
\end{aligned}
\]
Letting \(L\to\infty\), one gains \eqref{eq:tail-flux}.
This completes the proof.
\end{proof}

\begin{proof}[Proof of \cref{main:block}]
Taking \(m=1\), \(P_1=P\) and \(\eps_1=\eps\) in
\eqref{eq:finite-barrier-bound}, we obtain
\[
 u(t,x)\le\min\{1,(\eps/|x-P|)^p\},
 \ \  t\in\R,\ \  x_1>M.
\]
Letting \(t\to\infty\) one obtains that 
\[
 v(x)\le\min\left\{1,\left(\frac{\eps}{|x-P|}\right)^p\right\},
 \ \  x_1>M.
\]
Since \(v>0\) by \cref{main:exist}, we obtain
\[
  0<v(x)\le(\eps/R)^p,\ \  x_1\ge M,\  |x-P|\ge R
\]
for all sufficiently large \(R\). 
Thus \(v(x)\to0\) uniformly as
\(|x-P|\to\infty\) in \(\{x_1\ge M\}\). 
By \eqref{eq:flat-right-face}, the right face is flat for
\(|y|\ge\eps/2\). Thus applying \cref{thm:harmonic-tail} with
\(X=x-P\), one derives that
\[
  v(x)=h(0)|x-P|^{2-N}+O(|x-P|^{1-N})\ \ \text{as \(|x-P|\to\infty\)}
\]
uniformly for \(x_1\ge M\).

Finally, 
for \(x_1>M\) and each \(1\le j\le m\), we have
\[
 |x-P_j|=\sqrt{(x_1-M)^2+|y-y_j|^2}\ge x_1-M.
\]
It then can be inferred from \eqref{eq:finite-barrier-bound} that
\[
  \sup_{y\in\R^{N-1}}v(x_1,y)
  \le \frac{\sum_{j=1}^m\eps_j^p}{(x_1-M)^p}
  \longrightarrow0,\ \  x_1\to+\infty.
\]
This proves blocking in the sense of \eqref{block}.
\end{proof}
\begin{remark}
Retain the geometric assumptions of \cref{lem:blocking-barrier}, and
let \(\eps_*\) be given by \eqref{eq:main-epsilon} for the reaction \(f\).
If \(\eps_1=\cdots=\eps_m=\eps\), then for the reaction \(\lambda f\),
\(\lambda>0\), the sufficient condition for blocking in
\eqref{eq:finite-outlets} becomes
\[
  m\eps^p\le \left(\frac{\eps_*}{\sqrt{\lambda}}\right)^p
  \ \ \Longleftrightarrow\ \ 
  \eps\le \frac{\eps_*}{m^{1/p}\sqrt{\lambda}}.
\]

For the reaction \(f\), let \(\eps_1,\ldots,\eps_m\) satisfy
\eqref{eq:finite-outlets}, and let \(U\) solve \eqref{eq:intro-pde}
for \(t>0\). If \(0\le U(0,\cdot)\le W_0\) in \(\overline\Om\), it then can be inferred from
the comparison principle that \(0\le U(t,\cdot)\le W_0\) in \(\overline\Om\) for
every \(t\ge0\). Since \(|(x_1,y)-P_j|\ge x_1-M\) for \(x_1>M\), it follows
that
\[
  \sup_{t\ge0,\,y\in\R^{N-1}} U(t,x_1,y)
  \le \frac{\sum_{j=1}^m\eps_j^p}{(x_1-M)^p}
  \longrightarrow 0,\ \  x_1\to+\infty.
\]
\end{remark}

\begin{proof}[Proof of \cref{cor:periodic-blocking}]
Fix \(a,b>0\) with \(2b<M\), and write \(r=|y|\). The passage has
radius \(a\) for \(b\le x_1\le M-b\). At its right end, we join
\((M-b,a)\) to \((M,a+b)\) by a smooth arc in the \((x_1,r)\)-plane.
As shown in \cref{fig:wall-section}, the arc is tangent to \(r=a\)
at \((M-b,a)\) and to \(x_1=M\) at \((M,a+b)\).
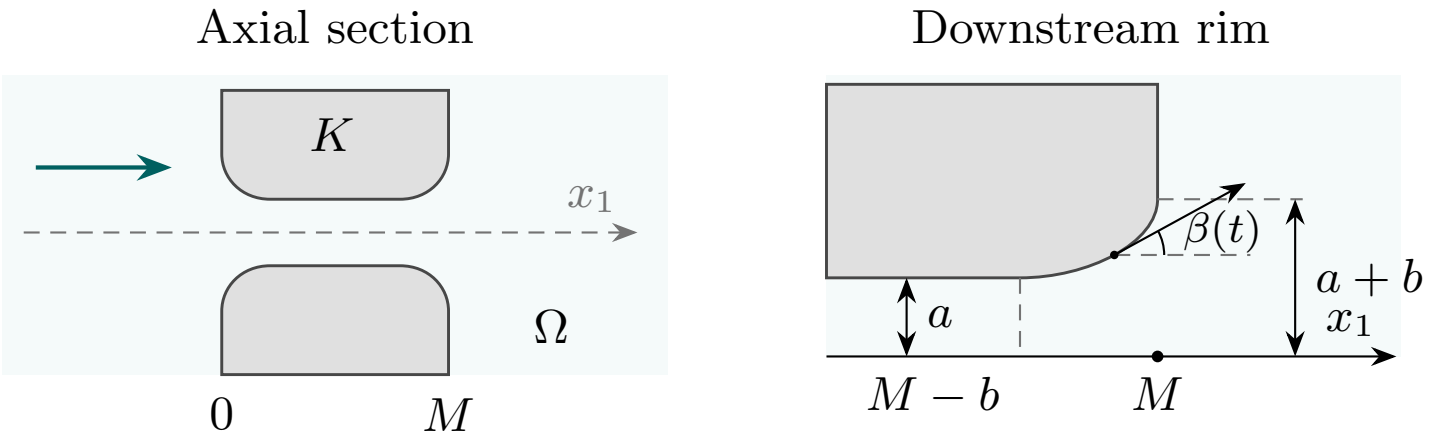
\begin{figure}[H]
\centering
\begin{tikzpicture}[x=1cm,y=1cm,>=Stealth,font=\footnotesize,
  wall/.style={draw=black!72,fill=gray!24,line width=.55pt},
  guide/.style={densely dashed,black!55},
  front/.style={teal!75!black,thick}]
\fill[teal!4] (0,-.94) rectangle (4.4,1.04);
\foreach \sign in {-1,1}{
  \begin{scope}[yscale=\sign]
  \path[wall] (1.45,.94)--(1.45,.52)
    .. controls (1.45,.36) and (1.58,.22) .. (1.77,.22)
    --(2.63,.22)
    .. controls (2.82,.22) and (2.95,.36) .. (2.95,.52)
    --(2.95,.94)--cycle;
  \end{scope}
}
\draw[guide,->] (.14,0)--(4.2,0) node[above left] {\(x_1\)};
\draw[front,->] (.22,.43)--(1.12,.43);
\node at (2.18,.65) {\(K\)};
\node at (3.63,-.62) {\(\Om\)};
\node[below] at (1.45,-.96) {\(0\)};
\node[below] at (2.95,-.96) {\(M\)};
\node at (2.2,1.36) {Axial section};
\begin{scope}[xshift=5.3cm]
\node at (1.9,1.36) {Downstream rim};
\fill[teal!4] (.15,-.82) rectangle (3.95,1.04);
\path[wall] (.15,.98)--(.15,-.30)--(1.43,-.30)
  .. controls (1.88,-.30) and (2.34,-.07) .. (2.34,.22)
  --(2.34,.98)--cycle;
\draw[->] (.15,-.82)--(3.92,-.82) node[above left] {\(x_1\)};
\draw[guide] (1.43,-.30)--(1.43,-.82) (2.34,.22)--(3.30,.22);
\draw[<->] (.68,-.82)--(.68,-.30) node[midway,right] {\(a\)};
\draw[<->] (3.25,-.82)--(3.25,.22) node[midway,right] {\(a+b\)};
\draw[guide] (2.05375,-.14875) -- ++(.90,0);
\draw[thin,->] (2.05375,-.14875) -- ++(.87,.4763);
\draw[thin] (2.38375,-.14875) arc[start angle=0,end angle=28.7,radius=.33];
\node[font=\scriptsize] at (2.77,.006) {\(\beta(t)\)};
\fill (2.05375,-.14875) circle (.8pt);
\fill (2.34,-.82) circle (1.1pt);
\node[below left] at (1.43,-.82) {\(M-b\)};
\node[below] at (2.34,-.82) {\(M\)};
\end{scope}
\end{tikzpicture}
\caption{Axial section of the round passage and its downstream rim.
The passage widens from radius \(a\) to radius \(a+b\) at the outlet.}
\label{fig:wall-section}
\end{figure}

Define the arc from \((M-b,a)\) to \((M,a+b)\) by
\begin{equation}\label{eq:rounding-arc}
  (x_1(t),r(t))=(M-b,a)
  +b\,\frac{\int_0^t(\cos\beta(s),\sin\beta(s))\dd s}
           {\int_0^1\cos\beta(s)\dd s},\ \  0\le t\le1,
\end{equation}
where  
\[
  \beta(t)=\frac{\pi}{2}
  \frac{e^{-1/t}}{e^{-1/t}+e^{-1/(1-t)}},\ \  0<t<1
\]
with \(\beta(0)=0\) and \(\beta(1)=\pi/2\).
Evaluating the first component of \eqref{eq:rounding-arc} at \(t=0\)
and \(t=1\) gives \(x_1(0)=M-b\) and \(x_1(1)=M\). 
Since \(\beta(1-s)=\pi/2-\beta(s)\), we have 
\[
  \int_0^1\sin\beta(s)\,\dd s=\int_0^1\cos\beta(s)\,\dd s,
\]
so \(r(1)-r(0)=b\) as well. Thus the arc runs from \((M-b,a)\) to
\((M,a+b)\).
Its unit tangent vector is \((\cos\beta(t),\sin\beta(t))\), which
equals \((1,0)\) at \(t=0\) and \((0,1)\) at \(t=1\). Since
\(\beta^{(k)}(0)=\beta^{(k)}(1)=0\) for every \(k\ge1\), the arc joins
the cylinder \(r=a\) and the wall \(x_1=M\) smoothly at the respective
endpoints. 
Since \(0<\beta(t)<\pi/2\) for \(0<t<1\), it is obvious that \(x_1'(t)>0\) on \((0,1)\)
by differentiating the first component of
\eqref{eq:rounding-arc}.
Thus the arc defines the passage radius on \([M-b,M]\) by
\[
  \rho(x_1(t))=r(t),\ \  0\le t\le1.
\]
Extend \(\rho\) to  \([0,M]\) by setting 
\[
  \rho(x_1)=a,\ \  b\le x_1\le M-b,
  \ \ 
  \rho(x_1)=\rho(M-x_1),\ \  0\le x_1\le b.
\]
The wall and the corresponding domain are
\begin{equation}\label{eq:rounded-domain}
  K=\{(x_1,y):0\le x_1\le M,\ |y|\ge\rho(x_1)\},\ \ 
  \Om=\R^N\setminus K.
\end{equation}
Since \(\rho(x_1)\ge a>0\) on \([0,M]\), the \(x_1\)-axis lies in \(\Om\).
For every \((x_1,y)\in\Om\), the line segment from \((x_1,y)\) to \((x_1,0)\)
also lies in \(\Om\). Hence \(\Om\) is path connected. 
Taking \(a=b=\eps/8\) with \(0<\eps<M\), we have
\(\rho(x_1)\le\rho(M)=a+b=\eps/4\) for \(0\le x_1\le M\). Hence
\[
  O=\{y:|y|<\rho(M)\}=B'_{\eps/4}(0).
\]
For every \(q=(M,y)\) with \(|y|\ge\eps/2\), the ball \(B_{\eps/4}(q)\)
lies in \(\{x_1>0,\ |x'|>\eps/4\}\), where \(x'\) denotes the transverse
coordinate. Thus
\[
  B_{\eps/4}(q)\cap\Om=B_{\eps/4}(q)\cap\{x_1>M\},
\]
which verifies \eqref{eq:flat-right-face}.

Let \(d=N-r\ge3\) and fix \(0<p<d-2\). Choose \(0<\eps<M\) with
\(\eps\le\eps_*\), where \(\eps_*\) is given by \eqref{eq:main-epsilon}
with \(N=d\). In \(\R^d\), let \(K\) and \(\Om\) be the wall and the domain
defined by \eqref{eq:rounded-domain} with \(a=b=\eps/8\).
By \cref{main:block}, the incoming solution \(u_d\) in \(\Om\) is blocked.

%

Consider the wall \(K\times\R^r\) in \(\R^N\), where \(N=d+r\).
Writing \(X=(x_1,y')\in\Om\) and \(y''\in\R^r\), we have
\begin{equation}\label{eq:blocking-product}
  \R^N\setminus(K\times\R^r)=\Om\times\R^r,\ \ 
  u(t,X,y'')=u_d(t,X).
\end{equation}
Every translation in \(y''\) preserves \(K\times\R^r\). Conversely,
if \((\eta,\zeta)\in\R^{d-1}\times\R^r\) is a transverse period
of this wall, then it preserves the  cross-section
\(B_{\eps/4}^{d-1}(0)\times\R^r\) at \(x_1=M\). Hence
\[
  B_{\eps/4}^{d-1}(0)+\eta=B_{\eps/4}^{d-1}(0),
\]
so \(\eta=0\). Thus \((\eta,\zeta)\) is a transverse period if and only if \(\eta=0\).
The space of transverse periods is therefore \(\{0\}\times\R^r\),
which has dimension \(r\).

Since \(u(t,X,y'')=u_d(t,X)\), we have
\[
  u_t-\Delta_{X,y''}u-f(u)
  =(u_d)_t-\Delta_Xu_d-f(u_d)=0
  \ \ \text{in }\R\times(\Om\times\R^r).
\]
At each \((X,y'')\in\partial\Om\times\R^r\), the outward unit normal
to the product domain is \(\nu=(\nu_d(X),0)\). Hence, for every \(t\in\R\),
\[
  \partial_\nu u
  =(\nabla_Xu_d,0)\cdot(\nu_d(X),0)
  =\partial_{\nu_d}u_d=0.
\]
Moreover, by the incoming condition for \(u_d\) one gets 
\[
  \sup_{(X,y'')\in\Om\times\R^r}|u(t,X,y'')-\phi(x_1-ct)|
  =\sup_{X\in\Om}|u_d(t,X)-\phi(x_1-ct)|
  \longrightarrow0,\ \  t\to-\infty.
\]
By \cref{main:exist}, \(u\) is the unique incoming solution in
\(\Om\times\R^r\). Let \(v_d\) be the stationary limit of \(u_d\). Since
\(u(t,x_1,y',y'')=u_d(t,x_1,y')\), letting \(t\to+\infty\) gives
\[
  v(x_1,y',y'')=v_d(x_1,y'),\ \  (x_1,y',y'')\in\Om\times\R^r.
\]
Hence, by the blocking of \(u_d\), one has 
\[
  \sup_{(y',y'')\in\R^{d-1}\times\R^r}v(x_1,y',y'')
  =\sup_{y'\in\R^{d-1}}v_d(x_1,y')
  \longrightarrow0,\ \  x_1\to+\infty.
\]
This completes the proof.
\end{proof}

\section{Propagation through a wide passage}\label{sec:large-passages}
We first show that the Dirichlet problem below admits a positive
solution \(\psi\) in the ball of critical radius \(R_0(f)\). Following
Berestycki, Hamel and Matano \cite[proof of Theorem~6]{BHM}, we then
compare the translates of \(\psi\) with the stationary limit \(v\) as
the ball moves through the passage.

\begin{lemma}\label{lem:ball-seed}
There exists \(R_0(f)>0\) such that, for each \(R>0\), the problem
\[
  -\Delta\psi=f(\psi)\ \ \text{in }B_R,\ \ 
  \psi=0\ \ \text{on }\partial B_R
\]
admits a solution with \(0<\psi<1\) in \(B_R\) if and only if
\(R\ge R_0(f)\). Every such solution satisfies
\[
  \max_{B_R}\psi>\theta,\ \ 
  \partial_\nu\psi<0\ \ \text{on }\partial B_R,
\]
where \(\nu\) is the outward unit normal to \(B_R\).
\end{lemma}

\begin{proof}
Set \(F(s)=\int_0^s f(\sigma)\dd\sigma\) for \(0\le s\le1\).
Since \(f>0\) on \((\theta,1)\), we have \(F(1)>0\).
By the variational argument of Ducasse and Rossi
\cite[Proposition~1 and Lemma~2]{DR}, the functional
\[
  J(w)=\int_{B_R}\left(\tfrac12|\nabla w|^2-F(w)\right)\dd x,
  \ \  w\in H^1_0(B_R),\ \ 0\le w\le1,
\]
has a minimizer \(\psi\) that solves the Dirichlet problem and
satisfies \(0\le\psi<1\) in \(B_R\). To show that \(\psi\not\equiv0\) for
large \(R\), we adapt the test function from the proof of
\cite[Lemma~3]{DR}. Here we choose \(\ell=1/\sqrt{F(1)}\) and assume
\(R>\ell/(1-3^{-1/N})\). The test function
\(w(x)=\min\{1,(R-|x|)/\ell\}\) equals one on \(B_{R-\ell}\) and
satisfies \(|\nabla w|=1/\ell\) in \(B_R\setminus\overline B_{R-\ell}\).
Since \(F(w)\ge0\) and \(R-\ell>3^{-1/N}R\), we have
\[
\begin{aligned}
  J(\psi)\le J(w)
  &\le -F(1)|B_{R-\ell}|+
        \frac{|B_R|-|B_{R-\ell}|}{2\ell^2}\\
  &=\frac{|B_1|F(1)}{2}\bigl(R^N-3(R-\ell)^N\bigr)<0=J(0).
\end{aligned}
\]
Thus \(\psi\not\equiv0\). For any nonzero solution \(0\le\psi\le1\),
the inequality \(-\Delta\psi=f(\psi)\ge0\), it follows from 
the strong maximum principle
and Hopf's lemma that \(\psi>0\) in \(B_R\) and \(\partial_\nu\psi<0\) on
\(\partial B_R\). If \(\max_{B_R}\psi\le\theta\), then \(\psi\) is harmonic
with zero boundary values, which forces \(\psi\equiv0\). Hence
\(\max_{B_R}\psi>\theta\).

Suppose that the Dirichlet problem in \(B_R\) admits a solution
\(\psi\) with \(0<\psi<1\) in \(B_R\). By the Rayleigh formula and
the equation for \(\psi\), there holds
\[
  \frac{\lambda_1(B_1)}{R^2}\int_{B_R}\psi^2
  \le \int_{B_R}|\nabla\psi|^2
  = \int_{B_R}f(\psi)\psi
  \le \|f'\|_\infty\int_{B_R}\psi^2,
\]
where \(\lambda_1(B_1)\) is the first Dirichlet eigenvalue of \(-\Delta\)
in \(B_1\). The last inequality follows from \(f(0)=0\) and
\(\|f'\|_\infty=\max_{[0,1]}|f'|\). Since \(\int_{B_R}\psi^2>0\),
every radius admitting such a solution satisfies
\(R\ge\sqrt{\lambda_1(B_1)/\|f'\|_\infty}\). 
Let \(R_0(f)\) be the infimum of all radii \(R>0\) for which the
Dirichlet problem in \(B_R\) admits a solution with \(0<\psi<1\).
By the preceding estimate, the Dirichlet problem admits a positive solution for every
\(R>1/((1-3^{-1/N})\sqrt{F(1)})\). Hence
\[
  0<\sqrt{\frac{\lambda_1(B_1)}{\|f'\|_\infty}}
  \le R_0(f)\le\frac{1}{(1-3^{-1/N})\sqrt{F(1)}}.
\]
As a result, if the Dirichlet problem in \(B_R\) admits a solution \(\psi\) with
\(0<\psi<1\) in \(B_R\), then \(R\) belongs to the set of radii
whose infimum is \(R_0(f)\). Namely \(R\ge R_0(f)\).

We now prove that for every \(R\ge R_0(f)\), the Dirichlet problem
in \(B_R\) admits a solution \(\psi\) with \(0<\psi<1\) in \(B_R\).
By the definition of \(R_0(f)\) as an infimum,
for each \(j\ge1\) there exists a radius
\(R_j\) with \(R_0(f)\le R_j<R_0(f)+1/j\) such that the Dirichlet
problem in \(B_{R_j}\) admits a solution \(\psi_j\) with
\(0<\psi_j<1\) in \(B_{R_j}\). Set \(w_j(x)=\psi_j(R_jx)\) for \(x\in B_1\).
Then
\[
  -\Delta w_j=R_j^2 f(w_j)\ \ \text{in }B_1,\ \ 
  w_j=0\ \ \text{on }\partial B_1,\ \ \max_{B_1}w_j>\theta.
\]
Since \(R_j\le R_0(f)+1\) and \(0\le w_j\le1\), we have
\[
  0\le R_j^2 f(w_j(x))
  \le (R_0(f)+1)^2\max_{[0,1]}f,\ \  j\ge1,\ \ x\in B_1.
\]
It follows from \cite[Chapter~9]{GT} and the compact embedding 
that there is  a subsequence (still writ it by \(w_j\))
converging in \(C^1(\overline B_1)\) to a solution \(w\) of
\[
  -\Delta w=R_0(f)^2 f(w)\ \ \text{in }B_1,\ \ 
  w=0\ \ \text{on }\partial B_1,\ \  0\le w\le1.
\]
Since \(\max_{\overline B_1}w=\lim_j\max_{\overline B_1}w_j\ge\theta>0\)
and \(-\Delta w\ge0\), the strong maximum principle implies \(w>0\) in \(B_1\).
Also, it then follows from \(f(1)=0\) and the mean value theorem that
\[
  -\Delta(1-w)+R_0(f)^2\|f'\|_\infty(1-w)
  =R_0(f)^2\bigl(\|f'\|_\infty(1-w)-f(w)\bigr)\ge0.
\]
Since \(1-w=1\) on \(\partial B_1\), it can be inferred from 
the strong maximum principle again that \(w<1\) in \(B_1\).

For \(R\ge R_0(f)\) set \(\underline\psi(x)=w(x/R)\) on \(B_R\). Then
\(\underline\psi=0\) on \(\partial B_R\) and
\[
  -\Delta\underline\psi
  =\left(\frac{R_0(f)}{R}\right)^2 f(\underline\psi)
  \le f(\underline\psi)\ \ \text{in }B_R.
\]
At \(R=R_0(f)\), it is obvious that
the Dirichlet problem admits a solution with \(0<\psi=\underline\psi<1\)
in \(B_{R_0(f)}\). For
\(R>R_0(f)\), the subsolution \(\underline\psi\) and the constant
supersolution \(1\) yield a solution \(\underline\psi\le\psi\le1\) with
zero boundary values. Applying the strong maximum principle to
\(1-\psi\), one concludes that \(\psi<1\) in \(B_R\). 
This completes the proof.
\end{proof}

Fix \(R\ge R_0(f)\) and let \(\psi\) be a positive solution of the
Dirichlet problem in \(B_R\) given by \cref{lem:ball-seed}.
For each center \(x_0\in\R^N\), define
\[
  \Psi_{x_0}(x)=
  \begin{cases}
    \psi(x-x_0), & x\in B_R(x_0),\\
    0,           & x\notin B_R(x_0).
  \end{cases}
\]

\begin{lemma}\label{lem:seed-sliding}
Let \(D\subset\R^N\) be an unbounded domain, and let
\(V\in C^2(D)\) satisfy \(-\Delta V=f(V)\) and \(0<V\le1\) in \(D\).
Let \(\gamma:[0,1]\to D\) be a continuous path with
\(B_R(\gamma(s))\subset D\) for every \(s\in[0,1]\).
Assume that \(V\ge\Psi_{\gamma(0)}\) in \(B_R(\gamma(0))\).
Then, for every \(s\in[0,1]\),
\[
  V(x)>\Psi_{\gamma(s)}(x)\ \ \text{for all }x\in B_R(\gamma(s)).
\]
\end{lemma}
\begin{proof}
Let
\[
  I=\{s\in[0,1]:V\ge\Psi_{\gamma(s)}\text{ in }D\}.
\]
The condition  \(V\ge\Psi_{\gamma(0)}\) in \(B_R(\gamma(0))\) implies
\(0\in I\). Since
\(s\mapsto\Psi_{\gamma(s)}(x)\) is continuous for each \(x\in D\), \(I\) is
closed in \([0,1]\).

Fix \(s\in I\) and set \(w=V-\Psi_{\gamma(s)}\). In \(B_R(\gamma(s))\), we have
\(w\ge0\) and
\[
  \Delta w=f(\Psi_{\gamma(s)})-f(V)\le\|f'\|_\infty w.
\]
It then follows from the strong maximum principle that
either \(w>0\) in \(B_R(\gamma(s))\) or \(w\equiv0\) there.
Since \(D\) is connected and unbounded and contains \(\gamma(s)\),
the continuous function \(x\mapsto |x-\gamma(s)|\) takes every value
in \([0,\infty)\). Hence there is some \(q\in D\) satisfying \(|q-\gamma(s)|=R\).
whence \(\Psi_{\gamma(s)}(q)=0\) and \(V(q)>0\), so by continuity
\(w\not\equiv0\) in \(B_R(\gamma(s))\). As a result, 
\(w>0\) in \(B_R(\gamma(s))\) from the strong maximum principle.

Since \(\psi\) is continuous on \(\overline B_R\) and vanishes on
\(\partial B_R\), choose \(0<a<R\) such that \(\psi\le\theta\) on
\(\overline B_R\setminus B_a\). The strict inequality at \(s\) gives
\[
  \min_{|\xi|\le a}\bigl(V(\gamma(s)+\xi)-\psi(\xi)\bigr)>0.
\]
By continuity of \((s',\xi)\mapsto V(\gamma(s')+\xi)-\psi(\xi)\)
and compactness of \(\overline B_a\), we have
\[
  V(\gamma(s')+\xi)>\psi(\xi),\ \  |\xi|\le a
\]
for every \(s'\in[0,1]\) sufficiently close to \(s\).
Fix such an \(s'\). For \(a<|x-\gamma(s')|<R\), it follows from the choice of \(a\) that
\(0\le \Psi_{\gamma(s')}(x)=\psi(x-\gamma(s'))\le\theta.\)
Hence \(f(\Psi_{\gamma(s')})=0\), whence
\[
  -\Delta(V-\Psi_{\gamma(s')})=f(V)\ge0.
\]
As \(|x-\gamma(s')|\uparrow R\), it holds 
\(\Psi_{\gamma(s')}(x)\to0\) uniformly. Since \(V>0\) in the ball, one infers that
\(\liminf_{|x-\gamma(s')|\uparrow R}(V-\Psi_{\gamma(s')})(x)\ge0\).
The maximum principle then yields \(V\ge\Psi_{\gamma(s')}\) in the annulus.
On \(D\setminus B_R(\gamma(s'))\), one has \(\Psi_{\gamma(s')}=0<V\).
Thus \(s'\in I\). This implies that \(I\) is open in \([0,1]\).
As a consequence, we have \(I=[0,1]\). This completes the proof.
\end{proof}

\begin{proof}[Proof of \cref{main:large-passage}]
Let \(R=R_0(f)\) and choose \(\psi\) as in \cref{lem:ball-seed}. Fix
\[
  x_-=-2Re_1,\ \  x_+=(M+2R)e_1.
\]
For each wall \(K\), it follows from \cref{main:exist} that \(v(x_1,y)\to1\) as
\(x_1\to-\infty\) uniformly in \(y\). Since \(\max_{B_R}\psi<1\), there is \(L>2R\) such that
\[
  \inf_{B_R(-Le_1)}v>\max_{B_R}\psi.
\]
Thus \(v(x)\ge\Psi_{-Le_1}(x)\) in \(\Om\), since \(\Psi_{-Le_1}=0\) outside
the ball. For every center \(x_0\) on the segment from \(-Le_1\) to \(x_-\),
we have \((x_0)_1\le-2R\) and hence
\[
  B_R(x_0)\subset\{x_1<0\}\subset\Om.
\]
Applying \cref{lem:seed-sliding} along this segment gives
\(v\ge\Psi_{x_-}\) in \(\Om\).

Suppose first that \(K\) admits a passage of radius \(R\), and let
\(\gamma\) be a path satisfying \eqref{eq:large-path}. We extend
\(\gamma\) from \(\gamma(0)\) in the direction \(-e_1\) and from
\(\gamma(1)\) in the direction \(e_1\). Since \(0\le k_1\le M\) for
every \(k\in K\), we have, for \(t\ge0\),
\[
\begin{aligned}
  |\gamma(0)-te_1-k|^2
  &=|\gamma(0)-k|^2+2t(k_1-\gamma_1(0))+t^2
    \ge|\gamma(0)-k|^2,\\
  |\gamma(1)+te_1-k|^2
  &=|\gamma(1)-k|^2+2t(\gamma_1(1)-k_1)+t^2
    \ge|\gamma(1)-k|^2.
\end{aligned}
\]
Thus both extensions remain at distance at least \(R\) from \(K\) by \eqref{eq:large-path}.
Continue them until they reach \(\{x_1<-R\}\) and \(\{x_1>M+R\}\),
respectively. Within these half-spaces, join the extended endpoints
to \(x_-\) and \(x_+\) by straight segments. Every center \(x_0\) on the
resulting path satisfies \(B_R(x_0)\subset\Om\), as shown in
\cref{fig:large-passage}. Since \(v\ge\Psi_{x_-}\),
one has  \(v\ge\Psi_{x_+}\) in \(\Om\) by \cref{lem:seed-sliding}.

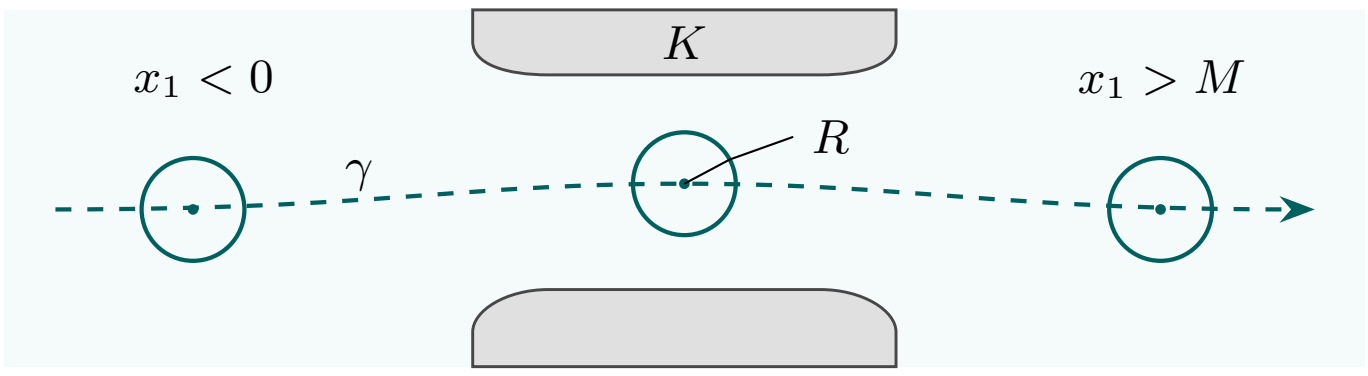
\begin{figure}[H]
\centering
\begin{minipage}{.84\linewidth}
\centering\small
\begin{tikzpicture}[x=1cm,y=1cm,>=Stealth,font=\footnotesize,
  wall/.style={draw=black!72,fill=gray!24,line width=.55pt},
  guide/.style={densely dashed,black!55},
  front/.style={teal!75!black,thick}]
\fill[teal!4] (0,-1.14) rectangle (9,1.22);
\path[wall] (3.10,1.22)--(3.10,1.01)
  .. controls (3.10,.86) and (3.32,.79) .. (3.60,.79)
  --(5.40,.79) .. controls (5.68,.79) and (5.90,.86) .. (5.90,1.01)
  --(5.90,1.22)--cycle;
\path[wall] (3.10,-1.14)--(3.10,-.91)
  .. controls (3.10,-.77) and (3.32,-.63) .. (3.60,-.63)
  --(5.40,-.63) .. controls (5.68,-.63) and (5.90,-.77) .. (5.90,-.91)
  --(5.90,-1.14)--cycle;
\draw[front,dashed,->] (.34,-.10)..controls (2.5,-.10) and (3.0,.07)..(4.50,.07)
  ..controls (6.0,.07) and (6.5,-.10)..(8.67,-.10);
\foreach \x/\y in {1.25/-.10,4.50/.07,7.65/-.10}{
  \draw[front] (\x,\y) circle (.34);
  \fill[teal!75!black] (\x,\y) circle (1pt);
}
\draw[thin] (4.50,.07)--(4.80,.23) (4.80,.23)--(5.22,.38) node[right] {\(R\)};
\node at (1.32,.76) {\(x_1<0\)};
\node at (7.66,.76) {\(x_1>M\)};
\node at (4.5,1.00) {\(K\)};
\node[above] at (2.35,-.10) {\(\gamma\)};
\end{tikzpicture}
\caption{A ball of radius \(R=R_0(f)\) moves through the passage along \(\gamma\).}
\label{fig:large-passage}
\end{minipage}
\end{figure}

We now consider the family of walls \(K_\varepsilon\) in the second
part of the theorem. Let \(v_\varepsilon\) be the stationary limit of
the incoming solution in \(\Omega_\varepsilon=\R^N\setminus K_\varepsilon\).
We claim that, for all sufficiently small \(\varepsilon>0\),
\[
  v_\varepsilon\ge\Psi_{x_+}\ \ \text{in }\Omega_\varepsilon.
\] 
Assume that the claim fails. Then there exist \(\varepsilon_j\downarrow0\)
and \(x_j\in\Omega_{\varepsilon_j}\) such that
\(v_{\varepsilon_j}(x_j)<\Psi_{x_+}(x_j)\) for every \(j\).
Since \(v_{\varepsilon_j}>0\) and \(\Psi_{x_+}=0\) outside \(B_R(x_+)\),
we have \(x_j\in B_R(x_+)\). Hence
\[
  \min_{\overline B_R(x_+)}(v_{\varepsilon_j}-\Psi_{x_+})<0,
  \ \  j\ge1.
\]

Fix a compact set \(C\subset\R^N\setminus(K_1\cup K_0)\).
If \(C\) met infinitely many \(K_{\varepsilon_j}\), we could choose,
along a subsequence, \(x_j\in C\cap K_{\varepsilon_j}\) with \(x_j\to x\in C\).
The hypothesis on \(K_\varepsilon\) then implies  that \(x\in K_1\cup K_0\),
a contradiction. Thus \(C\subset\Omega_{\varepsilon_j}\) for all large \(j\).
Since \(0<v_{\varepsilon_j}\le1\), it follows from the interior elliptic estimates that,
along a subsequence,
\[
  v_{\varepsilon_j}\to V
  \ \ \text{in }C^2_{\loc}(\R^N\setminus(K_1\cup K_0)),
\]
and \(V\) satisfies
\[
  -\Delta V=f(V),\ \  0\le V\le1
  \ \ \text{in }\R^N\setminus(K_1\cup K_0).
\]
Since \(V\) is bounded and \(K_0\) has locally zero Sobolev \(2\)-capacity,
Serrin's removability theorem \cite[Theorem~10]{Serrin1964},
applied locally in \(\R^N\setminus K_1\), implies that \(V\) extends
to a solution of \(-\Delta V=f(V)\) there, see also
\cite[Proof of Theorem~7]{BHM}.

Let \(D\) be the connected component of \(\R^N\setminus K_1\) containing
the extended path from \(x_-\) to \(x_+\). Every open ball of radius \(R\)
centered on this path lies in \(D\). Since
\(\overline B_R(x_-)\subset\{x_1<0\}\), then there holds
\[
  V(x)=\lim_{j\to\infty}v_{\varepsilon_j}(x)\ge\Psi_{x_-}(x),
  \ \  x\in\overline B_R(x_-).
\]
In particular, since \(V(x_-)\ge\psi(0)>0\), the strong maximum
principle yields that  \(V>0\) in \(D\). 
Applying \cref{lem:seed-sliding}
along the path yields
\[
  V>\Psi_{x_+}\ \ \text{in }B_R(x_+).
\]
On \(\partial B_R(x_+)\) we also have \(V>0=\Psi_{x_+}\). Since
\(\overline B_R(x_+)\subset\{x_1>M\}\), then
\[
  \lim_{j\to\infty}
  \min_{\overline B_R(x_+)}(v_{\varepsilon_j}-\Psi_{x_+})
  =\min_{\overline B_R(x_+)}(V-\Psi_{x_+})>0,
\]
a contradiction.

For any \(x_0\) with \((x_0)_1>M+R\), since \((x_+)_1=M+2R\), every point \(q\) on the
segment from \(x_+\) to \(x_0\) satisfies \(q_1>M+R\). Hence
\(B_R(q)\subset\{x_1>M\}\). By \cref{lem:seed-sliding}, \(v\ge\Psi_{x_0}\) in \(B_R(x_0)\). 
Since \(\psi>0\) in \(B_R\) and \(\psi=0\) on \(\partial B_R\), its maximum
is attained at some \(\xi_*\in B_R\). By \cref{lem:ball-seed},
\(\psi(\xi_*)>\theta\).
For any \(x\) with \(x_1>M+2R\), take \(x_0=x-\xi_*\). Then
\[
  (x_0)_1\ge x_1-|\xi_*|>M+R,\ \  |x-x_0|=|\xi_*|<R.
\]
Thus \(x\in B_R(x_0)\), and
\[
  v(x)\ge\Psi_{x_0}(x)=\psi(x-x_0)=\max_{B_R}\psi>\theta,
  \ \  x_1>M+2R.
\]

Set
\[
  b=\lim_{a\to\infty}\inf_{\{x_1>a\}}v(x)
  \ \ \text{and choose }x^j\text{ such that }\ \ 
  x_1^j\to+\infty,\ \  v(x^j)\to b.
\]
In particular, it holds \(b\ge\max_{B_R}\psi>\theta\). To prove that
\(v\) tends uniformly to \(1\), it suffices to show that \(b=1\).
For each integer \(j>M\), choose \(x^j\) with \(x_1^j>j\) and
\[
  0\le v(x^j)-\inf_{x_1>j}v(x)<1/j.
\]
Then \(x_1^j\to+\infty\) and \(v(x^j)\to b\). Since \(x_1^j\to+\infty\), for each \(\rho>0\) we have
\(B_\rho(x^j)\subset\{x_1>M\}\) for all sufficiently large \(j\).
As \(0<v\le1\), it follows from the 
interior elliptic estimates \cite[Chapters~6 and~9]{GT}
that, along a subsequence,
\(v(x^j+\cdot)\to w\) in \(C^2_{\loc}(\R^N)\)
 and \(-\Delta w=f(w)\) in \(\R^N\).
We have \(w(0)=b\). For every fixed \(X\in\R^N\), 
it can be deduced from the definition of \(b\)
and \(x_1^j+X_1\to+\infty\) that
\[
  w(X)=\lim_{j\to\infty}v(x^j+X)\ge b.
\]
Thus \(w\) attains its minimum at \(0\), and \(0\le\Delta w(0)=-f(b).\)
Since \(\theta< b\le1\) and \(f>0\) on \((\theta,1)\),
we obtain \(b=1\).  By the definition of \(b\) and the bound \(v\le1\),
one has \(v(x_1,y)\to1\) uniformly in \(y\) as \(x_1\to+\infty\).
The proof is complete.
\end{proof}

\section{Complete invasion and downstream limits}\label{sec:geometry-comparison}
Suppose that the incoming wave propagates to the right. By
\eqref{rightp} and \cref{main:exist}, we have
\begin{equation}\label{eq:two-hot-ends}
  \lim_{H\to\infty}
  \sup_{\{x\in\Om:\,|x_1|\ge H\}}(1-v(x))=0.
\end{equation}
The following lemma shows when 
a lower bound for \(v\) at both ends extends to all of \(\Om\).

\begin{lemma}\label{prop:two-hot-ends}
Assume that \(N\le3\) or that \(K\) satisfies \eqref{eq:fibres-intro}.
Let \(0\le v\le1\) solve \eqref{eq:intro-stationary}. If there exist
\(b\in(0,1)\) and \(H_0>0\) such that
\[
  v(x)\ge b,\ \  x\in\overline\Om,\ \  |x_1|\ge H_0,
\]
then \(v(x)\ge b\) for every \(x\in\overline\Om\).
\end{lemma}
\begin{proof}
Set \(g=\max\{b-v,0\}\) and take \(\eta_R(y)\) from \eqref{eq:log-cutoff} 
with \(d=N-1\). Since \(g=0\)
for \(|x_1|\ge H_0\) and \(\eta_R=0\) for \(|y|\ge R^2\), 
testing \eqref{eq:intro-stationary} with
\(g\eta_R^2\) and using \(\nabla g=-\mathbf{1}_{\{v<b\}}\nabla v\)
almost everywhere, we obtain
\[
  \int_\Om \eta_R^2|\nabla g|^2+\int_\Om f(v)g\eta_R^2
  =-2\int_\Om \eta_R g\,\nabla g\cdot\nabla\eta_R\le \frac12\int_\Om \eta_R^2|\nabla g|^2
     +2\int_\Om g^2|\nabla\eta_R|^2.
\]
Hence
\[
  \int_\Om \eta_R^2|\nabla g|^2
  \le 4\int_\Om g^2|\nabla\eta_R|^2.
\]
Since \(\eta_R=1\) on \(\{|y|\le R\}\), \(0\le g\le1\), and \(g=0\) for
\(|x_1|\ge H_0\), the preceding estimate and \eqref{eq:log-energy} yield
\[
  \int_{\Om\cap\{|y|\le R\}}|\nabla g|^2
  \le 4\int_{-H_0}^{H_0}\!\dd x_1
       \int_{\R^{N-1}}|\nabla\eta_R(y)|^2\,\dd y
  \le \frac{16\pi H_0}{\log R}.
\]
Letting \(R\to\infty\), one obtains that \(\nabla g=0\) almost everywhere in \(\Om\).
Since \(\Om\) is connected and \(g=0\) for \(|x_1|\ge H_0\), we have
\(g\equiv0\), hence \(v\ge b\) in \(\overline\Om\).

Assume \eqref{eq:fibres-intro}. Let \(x=(s,y)\in\partial\Om\) with
\(|y|>Y\). Since \(K_y\) is an interval containing both \(s\) and \(a\),
the segment from \(x\) to \((a,y)\) lies in \(K\). Its direction therefore
satisfies \((a-s)e_1\cdot\nu(x)\ge0\), or equivalently,
\[
  (s-a)\nu_1(x)\le0.
\]
Set \(w=b-v\) and suppose that \(m=\sup_{\Om}w>0\). We have
\[
  \Delta w=f(v)\ge0\ \ \text{in }\Om,\ \ 
  \partial_\nu w=0\ \ \text{on }\partial\Om,\ \ 
  w\le0\ \ \text{for }|x_1|\ge H_0.
\]
In particular, \(w\) is nonconstant. If \(w\) attained \(m\) in \(\Om\),
the strong maximum principle would force \(w\) to be constant.
If it attained \(m\) on \(\partial\Om\), then \(\partial_\nu w>0\) 
from Hopf's boundary point lemma. Thus \(w(x)<m\) for every
\(x\in\overline\Om\).

Choose \(H>H_0+|a|+1\). By continuity of \(w\) and compactness,
\[
  k=\max\left\{0,\,
    \max_{\overline\Om\cap\{|x_1-a|\le H,\ |y|\le Y+1\}}w
  \right\}<m.
\]
Thus \(w\le k\) outside the region \(\{|x_1-a|<H,\ |y|>Y\}\).
To prove the same bound inside this region, choose \(\beta>0\) such that
\(\beta H<\pi/2\) and set
\[
  Z(t,x)=k+e^{-\beta^2t}
  \frac{\cos(\beta(x_1-a))}{\cos(\beta H)},\ \  t\ge0.
\]
Then \(Z_t=\Delta Z\). Since \(\cos(\beta(x_1-a))\ge\cos(\beta H)>0\),
we have \(Z(0,x)\ge k+1\ge w(x)\) and \(Z\ge k\ge w\) on the
boundaries \(|x_1-a|=H\) and \(|y|=Y\). 
On \(\partial\Om\) with \(|y|>Y\), we have \((x_1-a)\nu_1\le0\)
by \eqref{eq:fibres-intro}, hence
\[
  \partial_\nu Z
  =-\frac{\beta e^{-\beta^2t}}{\cos(\beta H)}
    \sin(\beta(x_1-a))\,\nu_1\ge0=\partial_\nu w.
\]
It follows from the comparison principle (as in the proof of \cite[Lemma~5.2]{BHM}) that 
\[
  w(x)\le Z(t,x)\le k+\frac{e^{-\beta^2t}}{\cos(\beta H)},
  \ \  t\ge0.
\]
Letting \(t\to\infty\) gives \(w\le k\) inside the region.
Hence \(m=\sup_\Om w\le k<m\), a contradiction. We conclude that
\(w\le0\), that is, \(v\ge b\) in \(\overline\Om\). The proof is complete.
\end{proof}

\begin{proof}[Proof of \cref{main:after-transmission}]
If \(N=2\), then \(v\equiv1\) in \(\Om\) by \cref{main:invasion} with \(r=0\).
It remains to consider \(N=3\), or \(N\ge4\) with \(K\) satisfying
\eqref{eq:fibres-intro}.
Fix \(b\in(0,1)\). By \eqref{eq:two-hot-ends}, there exists \(H_b>0\)
such that
\[
  v(x)\ge b,\ \  x\in\overline\Om,\ \  |x_1|\ge H_b.
\]
By \cref{prop:two-hot-ends}, \(v\ge b\) throughout \(\overline\Om\).
Letting \(b\uparrow1\) and using \(v\le1\), we obtain \(v\equiv1\).
This completes the proof.
\end{proof}

\begin{proof}[Proof of \cref{main:side-chamber}]
Fix \(N\ge4\) and write \(x=(x_1,y)\), where
\(y=(y_1,\ldots,y_{N-1})\in\R^{N-1}\). Fix
\(0<p<N-3\) and choose \(0<\eps<1\) sufficiently small that
\[
  \eps^2\max_{[0,1]}f
  \le p(N-3-p)(1-\theta/2)(\theta/2)^{1+2/p}.
\]
Set
\[
  h(t)=
  \begin{cases}
    0, & t\le0,\\
    \exp(1-1/t), & t>0.
  \end{cases}
\]
Let \(\rho:[0,2]\to(0,\infty)\) be the radius function in
\eqref{eq:rounding-arc}--\eqref{eq:rounded-domain} with
\(M=2\) and \(a=b=\eps/8\).
Set
\[
\mathcal C=\{x:h(4-x_1)+h(x_1-6)+h(1-y_1)<1\}.
\]
Define
\begin{equation}\label{eq:sidechamber-domain}
\begin{aligned}
  \Om={}&\{x:h(1-x_1)+h(x_1-9)+h(-1-y_1)>1\}\cup \mathcal C\\
  &{}\cup\left\{x:-2\le y_1\le0,\ \
    (x_1-5)^2+\sum_{i=2}^{N-1}y_i^2<\rho(y_1+2)^2\right\}.
\end{aligned}
\end{equation}
Let \(R=R_0(f)\), the smallest radius for which the Dirichlet problem
in \cref{lem:ball-seed} has a solution \(0<\psi<1\) in \(B_R\).

\begin{figure}[H]
\centering
\begin{tikzpicture}[x=.9cm,y=.9cm,>=Stealth,font=\footnotesize,
  wall/.style={draw=black!70,fill=gray!23,line width=.55pt}]
\fill[teal!4] (0,-1.88) rectangle (8.6,2.0);
\foreach \offset/\sgn in {0/1,8.5/-1}{
  \begin{scope}[shift={(\offset,0)},xscale=\sgn]
  \path[wall] (1.50,2.0)--(1.50,.04)
    .. controls (1.50,-.16) and (1.66,-.26) .. (1.86,-.26)
    --(4.03,-.26)
    .. controls (4.11,-.26) and (4.15,-.22) .. (4.15,-.15)
    --(4.15,.19)
    .. controls (4.15,.27) and (4.11,.31) .. (4.03,.31)
    --(3.36,.31)
    .. controls (3.22,.31) and (3.15,.40) .. (3.15,.56)
    --(3.15,2.0)--cycle;
  \end{scope}
}
\draw[teal!75!black,thick,->] (.42,-1.30)--(8.12,-1.30)
  node[below left,font=\scriptsize] {\(x_1\)};
\node[below right,font=\scriptsize] at (.42,-1.30) {\(y_1=-3-R\)};
\draw[teal!75!black,thick] (2.85,-1.30) circle (.42);
\fill[teal!75!black] (2.85,-1.30) circle (1.2pt);
\draw[teal!75!black] (2.85,-1.30)--(2.85,-.88)
  node[midway,right,inner sep=1pt,font=\scriptsize] {\(R\)};
\draw[<->] (5.75,-1.30)--(5.75,-.26)
  node[midway,right,font=\scriptsize] {\(R+1\)};
\node[above,font=\scriptsize] at (5.75,-.26) {\(y_1=-2\)};
\draw[black,thick,dashed,->] (4.25,.61)--(4.25,2.0)
  node[pos=.63,right=1.5pt,inner sep=.5pt,font=\scriptsize] {\(v\to0\)};
\fill (4.25,.61) circle (1.25pt) node[left=2pt,font=\scriptsize] {\((5,1)\)};
\node[align=center,font=\scriptsize,inner sep=1pt] (entrance) at (2.30,.43)
  {narrow\\entrance};
\draw[thin] (entrance.east)--(3.20,.07)--(4.25,.07);
\node at (2.29,1.20) {\(K\)};
\node at (6.20,1.20) {\(K\)};
\node at (.75,1.20) {\(x_1<0\)};
\node at (7.80,1.20) {\(x_1>10\)};
\end{tikzpicture}
\caption{A ball of radius \(R=R_0(f)\) passes below the wall, and \(v\to0\)
along the dashed ray \((5,r,0,\ldots,0)\), \(r\ge1\).}
\label{fig:cold-side-end}
\end{figure}
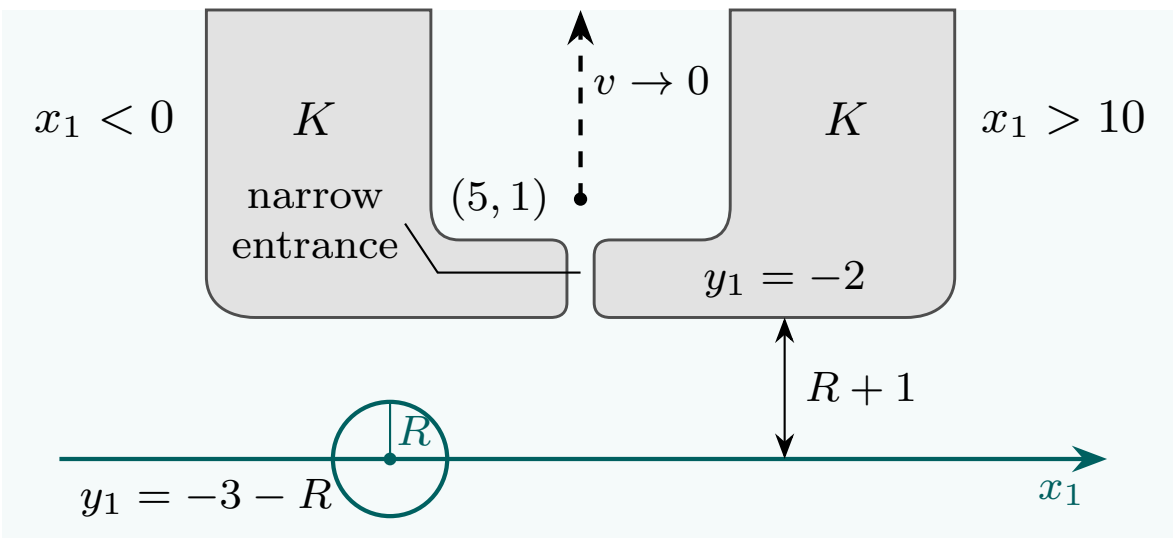
By \eqref{eq:sidechamber-domain} and the rounding construction in
\eqref{eq:rounding-arc}, \(\Om\) is a connected domain with uniformly
smooth boundary, and \(K=\R^N\setminus\Om\subset[0,10]\times\R^{N-1}\).
Since \(K\subset\{y_1\ge-2\}\), we have
\[
  \dist\bigl((s,-3-R,0,\ldots,0),K\bigr)\ge R+1,\ \  s\in\R.
\]
Thus \(K\) admits a passage of radius \(R\). By \cref{main:large-passage},
\[
  \lim_{x_1\to+\infty}\sup_{y\in\R^{N-1}}|1-v(x_1,y)|=0.
\]
The corresponding limit as \(x_1\to-\infty\) follows from
\cref{main:exist} As a result, one has \eqref{eq:two-hot-ends}.

It remains to prove that
\(v(5,r,0,\ldots,0)\to0\)  as \(r\to+\infty\).
Fix \(0<\delta\le\theta/2\) and
define
\[
  W_\delta(x)=
  \begin{cases}
    \displaystyle
    \delta+(1-\delta)
    \left(\frac{\eps}{\max\{\eps,|y|\}}\right)^p,
      & x\in\mathcal C,\\
    1, & x\in\Om\setminus\mathcal C.
  \end{cases}
\]
We have \(W_\delta=1\) in \(\Om\cap\{|y|<\eps\}\), which contains
\(\{x:y_1=0,\ (x_1-5)^2+|y|^2<(\eps/4)^2\}\).
In \(\mathcal C\), \(W_\delta\) is radial in \(y\in\R^{N-1}\) and independent of \(x_1\).
As in the proof of \cref{lem:blocking-barrier}, we have 
\[
  -\Delta W_\delta
  =p(N-3-p)(1-\delta)\eps^p|y|^{-p-2},
  \ \  x\in\mathcal C, \ |y|>\eps.
\]
If \(\theta<W_\delta<1\), then
\((\eps/|y|)^p=(W_\delta-\delta)/(1-\delta)>\theta/2\).
Since \(1-\delta\ge1-\theta/2\), it follows from the choice of \(\eps\) that
\[
  -\Delta W_\delta
  \ge \frac{p(N-3-p)(1-\theta/2)(\theta/2)^{1+2/p}}{\eps^2}
  \ge \max_{[0,1]}f \ge f(W_\delta).
\]
If \(W_\delta(x)\in[0,\theta]\cup\{1\}\) and \(|y|\ne\eps\), then
\(-\Delta W_\delta(x)\ge 0=f(W_\delta(x))\).
Let \(r=|y|\) in \(\mathcal C\). Then
\[
  \partial_r W_\delta(\eps^-)-\partial_r W_\delta(\eps^+)
  =\frac{p(1-\delta)}{\eps}>0.
\]
Thus \(-\Delta W_\delta\ge f(W_\delta)\) in the sense of distributions in \(\Om\).

It remains to show that \(\partial_\nu W_\delta(x)\ge0\)
for \(x\in\partial\Om\cap\partial\mathcal C\) with \(|y|>\eps\).
By \eqref{eq:sidechamber-domain}, an outward normal there is
\[
  \bigl(-h'(4-x_1)+h'(x_1-6),-h'(1-y_1),0,\ldots,0\bigr).
\]
Thus \(\nu_{y_1}\le0\) since \(h'\ge0\).
At each such point, \(h(1-y_1)\le1\) by the definition of \(\mathcal C\).
Since \(h(t)>1\) for \(t>1\), this implies \(y_1\ge0\).
Hence
\[
  \partial_\nu W_\delta
  =-p(1-\delta)\eps^p|y|^{-p-2}y_1\nu_{y_1}\ge0,\ \  |y|>\eps.
\]
Thus \(W_\delta\) is a weak stationary supersolution.

Since \(\mathcal C\subset\{x_1>3\}\) and \(\phi\) is decreasing,
it follows from \eqref{eq:intro-incoming} and
\(\phi(+\infty)=0\) that
\[
  0\le\sup_{x\in\Om, \ x_1>3}u(t,x)
  \le \sup_{x\in\Om}|u(t,x)-\phi(x_1-ct)|+\phi(3-ct)
  \longrightarrow0,\ \  t\to-\infty.
\]
For all sufficiently negative \(t\), \(u(t,x)\le\delta\le W_\delta(x)\)
for \(x\in\mathcal C\), and \(u(t,x)\le1=W_\delta(x)\)
for \(x\in\Om\setminus\mathcal C\). By comparison,
\(u(t,x)\le W_\delta(x)\) for all \(t\in\R\) and \(x\in\Om\).
For \(r\ge1\), \(x=(5,r,0,\ldots,0)\in\mathcal C\) and \(|y|=r>\eps\). Hence
\[
  0<v(x)=\lim_{t\to+\infty}u(t,x)
  \le W_\delta(x)=\delta+(1-\delta)\left(\frac{\eps}{r}\right)^p.
\]
Letting \(\delta\downarrow0\), one arrives at
\[
  0<v(5,r,0,\ldots,0)\le\left(\frac{\eps}{r}\right)^p
  \longrightarrow0,\ \  r\to+\infty.
\]
This completes the proof.
\end{proof}

\begin{proof}[Proof of \cref{thm:downstream-limit}]
Choose \(\zeta\in C_c^\infty(B_1)\) with \(\int_{B_1}\zeta\,\dd x=1\).
For \(s>M+1\), we have \(se_1+B_1\subset\Om\). Testing the equation
\(-\Delta_x v(se_1+x)=f(v(se_1+x))\) in \(B_1\) against \(\zeta\) yields 
\begin{equation}\label{eq:downstream-test}
  \int_{B_1} f(v(se_1+x))\zeta(x)\,\dd x
  =-\int_{B_1} v(se_1+x)\Delta\zeta(x)\,\dd x.
\end{equation}
Since \(se_1+B_1\subset\{x_1>s-1\}\), it then follows from 
\eqref{eq:uniform-downstream-limit} that
\[
  \lim_{s\to+\infty}\sup_{x\in B_1}|v(se_1+x)-\ell|=0.
\]
Letting \(s\to+\infty\) in \eqref{eq:downstream-test}, one arrives at
\[
  f(\ell)=-\ell\int_{B_1}\Delta\zeta\,\dd x=0.
\]
Hence \(\ell\in[0,\theta]\cup\{1\}\).

Suppose \(0<\ell<\theta\) and fix \(m\in(0,\ell)\). 
By \cref{main:exist}, one has that \(v(x_1,y)\to1\) as \(x_1\to-\infty\),
uniformly in \(y\).
Since \(m<\ell<1\), then from
\eqref{eq:uniform-downstream-limit}, 
there exists \(H>M\) such that
\[
  v(x_1,y)\ge m,\ \  |x_1|\ge H,\ \  y\in\R^2.
\]
As \(N=3\), it follows from \cref{prop:two-hot-ends} that
\(v\ge m\) in \(\Om\).

Fix \(0<\varepsilon<m/(2\theta)\) and set
\[
  W=\min\{v,(1+\varepsilon)v-\varepsilon\theta\}
  =
  \begin{cases}
    v, & v\ge\theta,\\
    v-\varepsilon(\theta-v), & v<\theta.
  \end{cases}
\]
Then \(m/2\le W\le v\). Since \(-\Delta v=f(v)\ge0\) and \(\partial_\nu v=0\), both \(v\) and
\((1+\varepsilon)v-\varepsilon\theta\) are superharmonic with zero normal
derivative. Hence \(W\) satisfies
\(\int_\Om\nabla W\cdot\nabla\zeta\,\dd x\ge0\) for every nonnegative
\(\zeta\in C_c^\infty(\overline\Om)\). On \(\{v>\theta\}\),
we have \(-\Delta W=f(v)=f(W)\), while on \(\{v\le\theta\}\) we have
\(0<W\le\theta\) and hence \(f(W)=0\). As a result \(W\) is a weak stationary
supersolution.

Since \(u(t,x)\uparrow v(x)\) as \(t\to+\infty\), we have
\(u(t,x)\le v(x)=W(x)\) for all \(t\in\R\) whenever \(v(x)\ge\theta\).
By \cref{main:exist}, one obtains that \(v(x_1,y)\to1\) uniformly in \(y\) as
\(x_1\to-\infty\). Hence there exists \(L>0\) such that \(v(x)>\theta\)
for \(x_1<-L\), so \(\{v<\theta\}\subset\{x_1\ge-L\}\). 
By \eqref{eq:intro-incoming} and \(\phi(+\infty)=0\), taking \( s\to-\infty\) one gets 
\[
  0\le \sup_{\substack{x\in\Om,\ v(x)<\theta}} u(s,x)
  \le \sup_{x\in\Om}|u(s,x)-\phi(x_1-cs)|+\phi(-L-cs)
  \longrightarrow0.
\]
Thus \(u(s,\cdot)\le W\) in \(\Om\) for every sufficiently
negative \(s\). Given \(t\in\R\), choose \(s<t\) such that  
\(u(s,\cdot)\le W\) in \(\Om\). It then follows from the comparison principle
on \([s,t]\) that \(u(t,\cdot)\le W\) in \(\Om\). Letting \(t\to+\infty\), we obtain
\[
  v(x)\le W(x)\le v(x)+\varepsilon(v(x)-\theta),\ \  x\in\Om.
\]
Since \(\varepsilon>0\), we have \(v\ge\theta\) in \(\Om\). Hence
\(\ell=\lim_{x_1\to+\infty}v(x_1,0)\ge\theta\), contradicting \(\ell<\theta\).
This completes the proof.
\end{proof}

By \eqref{eq:bounded-outlet-sum}, \(G\) is locally finite. Hence for
each \(y\in\R^2\) we may choose \(q\in G\) such that \(|y-q|=\dist(y,G)\).

\begin{lemma}\label{lem:outlet-potential}
Assume \eqref{eq:bounded-outlet-sum}. For each sufficiently small
\(\eps>0\), let \(v\) be the stationary limit of the incoming solution
in \(\Om_G\) constructed with
\(a=b=\eps/8\). Then there exist \(H>0\) and \(0<C_1\le C_2\) such that,
for all \(s\ge H\) and \(y\in\R^2\),
\begin{equation}\label{eq:outlet-potential-comparison}
 C_1\sum_{p\in G}\frac{1}{\sqrt{s^2+|y-p|^2}}
 \le v(M+s,y)
 \le C_2\sum_{p\in G}\frac{1}{\sqrt{s^2+|y-p|^2}}
 \le \frac{\theta}{4}.
\end{equation}
\end{lemma}
\begin{proof}
Set \(H=\eps(8/\theta)^2\). Take \(0<\eps<M\) sufficiently
small such that
\[
  4A(H+\eps)<1\ \ \text{and}\ \ 
  \eps^2\max_{[0,1]}f\le\frac14(\theta/8)^5.
\]
For distinct \(p,q\in G\), it follows from 
\eqref{eq:bounded-outlet-sum}  and
\(4A(H+\eps)<1\) that
\[
  2\rho(x_1)\le\frac{\eps}{2}<\frac1A\le |p-q|,
  \ \  0\le x_1\le M.
\]
Hence \(B'_{\rho(x_1)}(p)\cap B'_{\rho(x_1)}(q)=\varnothing\). 
Following \cref{lem:blocking-barrier}, define
\[
 b(r)=
 \begin{cases}
  1, & 0\le r\le\eps,\\
  \sqrt{\eps/r}, & \eps<r<H,\\
  \sqrt{\eps H}/r, & r\ge H.
 \end{cases}
\]
Then \(b\) is continuous, \(b(\eps)=1\) and
\(b(H)=\sqrt{\eps/H}=\theta/8\). Let \(r=|x|\) for \(x\in\R^3\).
Then for \(\eps<r<H\), it holds
\begin{equation}\label{eq:outlet-annulus-bound}
 -\Delta b(|x|)
 =-b''(r)-\frac{2}{r}b'(r)
 =\frac{\sqrt{\eps}}{4r^{5/2}}
 \ge\frac{\sqrt{\eps}}{4H^{5/2}}
 =\frac{(\theta/8)^5}{4\eps^2}
 \ge\max_{[0,1]}f.
\end{equation}
In addition, there hold \(\Delta b(|x|)=0\) for \(|x|<\eps\) or \(|x|>H\). 
At \(r=\eps\) or \(r=H\), one has
\[
 b'(\eps^-)=0>b'(\eps^+)=-\frac{1}{2\eps},\ \ 
 b'(H^-)=-\frac{\theta}{16H}>b'(H^+)=-\frac{\theta}{8H}.
\]
Hence \(-\Delta b(|x|)\ge0\) in the sense of distributions on \(\R^3\).

Let \(x=(M+s,y)\) with \(s\ge0\). Choose \(q\in G\) such that
\(|y-q|=\dist(y,G)\). Then for every \(p\in G\setminus\{q\}\), one has
\(|p-q|\le |p-y|+|y-q|\le 2|y-p|\le 2|x-(M,p)|\).
Since \(b(r)\le\sqrt{\eps H}/r\) for \(r>0\), it then follows from 
 \eqref{eq:bounded-outlet-sum}, \(\sqrt{\eps/H}=\theta/8\),
and \(2AH<1\) that
\[
  \sum_{p\in G\setminus\{q\}} b(|x-(M,p)|)
  \le 2\sqrt{\eps H}\sum_{p\in G\setminus\{q\}}\frac1{|p-q|}
  \le 2A\sqrt{\eps H}
  = 2AH\,\frac{\theta}{8}
  \le \frac{\theta}{8}.
\]
Fix \(q_0\in G\) and \(R>0\). If \(|x-(M,q_0)|\le R\) and \(|p-q_0|>2R\), then
\[
  b(|x-(M,p)|)
  \le \frac{\sqrt{\eps H}}{|p-q_0|-R}
  \le \frac{2\sqrt{\eps H}}{|p-q_0|}.
\]
Since \(\sum_{p\ne q_0}|p-q_0|^{-1}\le A\) by \eqref{eq:bounded-outlet-sum},
the series \(\sum_{p\in G} b(|x-(M,p)|)\)  converges uniformly on \(\overline B_R((M,q_0))\).

For \(0<\delta\le\theta/8\), set \(W_\delta=1\) for \(x_1<M\) and
\[
 W_\delta(x)=\min\left\{1,\,
 \delta+\sum_{p\in G}b(|x-(M,p)|)\right\},\ \  x_1\ge M.
\]
If \(W_\delta\le\theta\) or \(W_\delta=1\),
it is easy to show that \(-\Delta W_\delta\geq 0=f(W_\delta)\).
If \(\theta<W_\delta(x)<1\),  then 
\(W_\delta=\delta+\sum_{p\in G}b(|x-(M,p)|)\). 
Since \(-\Delta b(|x-(M,p)|)\ge0\) for every \(p\ne q\), one infers from 
\eqref{eq:outlet-annulus-bound}  that
\( -\Delta W_\delta
 \ge -\Delta b(|x-(M,q)|)
 \ge \max_{[0,1]} f
 \ge f(W_\delta).\)
The reflection argument of \cref{lem:blocking-barrier}
then shows that \(W_\delta\) is a weak Neumann supersolution in \(\Om\).

It follows from \eqref{eq:intro-incoming} that \(u(t,\cdot)\le\delta\) on \(x_1\ge M\)
for all sufficiently negative \(t\). Since \(u\le1=W_\delta\) on
\(x_1<M\), it then can be derived from the comparison principle 
that \(u(t,\cdot)\le W_\delta\) for every
\(t\in\R\) in \(\Om\). For \(x=(M+s,y)\) with \(s\ge H\) and every \(p\in G\),
we have \(|x-(M,p)|\ge H\). Hence
\(b(|x-(M,p)|)=\frac{\sqrt{\eps H}}{\sqrt{s^2+|y-p|^2}}.\)
For \(s\ge H\) and \(y\in\R^2\), let \(\delta\downarrow0\) and then
\(t\to+\infty\) in \(u(t,M+s,y)\le W_\delta(M+s,y)\). Then
\[
  v(M+s,y)
  \le \sqrt{\eps H}\sum_{p\in G}\frac{1}{\sqrt{s^2+|y-p|^2}}
  \le \sqrt{\eps H}\left(\frac1H+2A\right)
  =\frac{\theta}{8}(1+2AH)
  \le\frac{\theta}{4}.
\]

Again by \cref{main:exist}, one gets that  
\(v(x_1,y)\to1\) uniformly in \(y\) as \(x_1\to-\infty\),
hence there is  \(L>0\) such that
\( v(-L,y)\ge\tfrac12\) for \(y\in\R^2\). 
By Harnack's inequality \cite[Chapter~8]{GT}, 
there exists \(C\ge1\) independent of \(p\in G\) such that
\[
  \inf_{\substack{|x-(M,p)|=\eps,\ x_1\ge M}}v(x)
  \ge \frac{v(-L,p)}{C}\ge\frac{1}{2C},
  \ \  p\in G.
\]
Fix a finite set \(F\subset G\) and \(q\in G\). For \(x_1\ge M\) with
\(|x-(M,q)|=\eps\), one has that
\(|x-(M,p)|\ge |p-q|-\eps\ge |p-q|/2\) for \(p\ne q\).
It then follows from \eqref{eq:bounded-outlet-sum} that
\[
  \sum_{p\in F}\frac{1}{|x-(M,p)|}
  \le \frac{1}{\eps}
     +2\sum_{p\in F\setminus\{q\}}\frac{1}{|p-q|}
  \le \frac{1}{\eps}+2A.
\]
Since \(v(x)\ge 1/(2C)\) on this hemisphere, we obtain
\[
  \frac{1}{2C(\eps^{-1}+2A)}
  \sum_{p\in F}\frac{1}{|x-(M,p)|}
  \le \frac{1}{2C}\le v(x).
\]
By even reflection one obtains that 
\[
  -\Delta w\ge0 \ \ \text{in }D,\ \ 
  w\ge0 \ \ \text{on }\partial D,\ \ 
  \liminf_{\substack{x\in D,\ |x|\to\infty}}w(x)\ge0.
\]
Hence \(w\ge0\) in \(\overline D\) by the maximum principle.
For \(s\ge H\) and \(y\in\R^2\), there holds 
\(\inf_{p\in G}|(M+s,y)-(M,p)|\ge s>\eps\).
Hence
\[
  \sum_{p\in G}\frac1{\sqrt{s^2+|y-p|^2}}
  =\sup_{\substack{F\subseteq G\\ \#F<\infty}}
   \sum_{p\in F}\frac1{\sqrt{s^2+|y-p|^2}}
  \le 2C(\eps^{-1}+2A)\,v(M+s,y).
\]
This completes the proof.
\end{proof}

\begin{proof}[Proof of \cref{prop:outlet-decay}]
Since \(u(t,\cdot)\) increases to \(v\) as \(t\to\infty\), it follows from
\eqref{eq:outlet-potential-comparison} that
\[
  u(t,M+s,y)\le v(M+s,y)\le\frac{\theta}{4},
  \ \  t\in\R,\ s\ge H,\  y\in\R^2.
\]
Fix \(y\in\R^2\). For \(s\ge H\) and \(p\in G\), it holds
\[
  0\le\frac{1}{\sqrt{s^2+|y-p|^2}}
  \le\frac{1}{\sqrt{H^2+|y-p|^2}}.
\]
Taking \(s=H\) in \eqref{eq:outlet-potential-comparison}, we obtain
\(\sum_{p\in G}(H^2+|y-p|^2)^{-1/2}<\infty\). Hence, 
one has from \eqref{eq:outlet-potential-comparison} that
\[
  0\le v(M+s,y)
  \le C_2\sum_{p\in G}\frac1{\sqrt{s^2+|y-p|^2}}
  \longrightarrow0,\ \  s\to\infty.
\]

Fix \(R>0\). For each \(y\in\R^2\), choose \(q\in G\) such that \(|y-q|=\dist(y,G)\).
By \eqref{eq:bounded-outlet-sum}, one obtains that
\[
  \#(G\cap B'_R(q))
  =1+\sum_{\substack{p\in G,\ 0<|p-q|<R}}1
  \le 1+R\sum_{p\in G\setminus\{q\}}\frac1{|p-q|}
  \le 1+AR.
\]
Since \(|y-q|\le |y-p|\), we have \(|p-q|\le 2|y-p|\). Thus for \(s\ge H\), one gets
\[
  \frac{1}{\sqrt{s^2+|y-p|^2}}
  \le
  \begin{cases}
    1/s,       & |p-q|<R,\\
    2/|p-q|,   & |p-q|\ge R.
  \end{cases}
\]
It then follows from \eqref{eq:outlet-potential-comparison} that
\[
 \sup_{y\in\R^2}v(M+s,y)
 \le C_2\left(\frac{1+AR}{s}
      +2\sup_{q\in G}\sum_{|p-q|\ge R}\frac{1}{|p-q|}\right),
 \ \  s\ge H.
\]
For every \(R>0\), one obtains that
\[
  \limsup_{s\to\infty}\sup_{y\in\R^2}v(M+s,y)
  \le 2C_2\sup_{q\in G}
  \sum_{\substack{p\in G,\ |p-q|\ge R}}\frac1{|p-q|}.
\]
Letting \(R\to\infty\), it follows from \eqref{eq:uniform-outlet-tail}
that \(\lim_{s\to\infty}\sup_{y\in\R^2}v(M+s,y)=0\).

Taking \(y=q\in G\) in \eqref{eq:outlet-potential-comparison} and using
\(\sqrt{s^2+|p-q|^2}\le\sqrt2\,|p-q|\) for \(|p-q|\ge s\), we obtain
\[
  \sup_{q\in G}\sum_{\substack{p\in G,\ |p-q|\ge s}}\frac1{|p-q|}
  \le \frac{\sqrt2}{C_1}\sup_{y\in\R^2}v(M+s,y),\ \  s\ge H.
\]
If \(\sup_{y\in\R^2}v(M+s,y)\to0\) as \(s\to\infty\), then
\eqref{eq:uniform-outlet-tail} holds.
If \eqref{eq:uniform-outlet-tail} fails, then
\[
 \inf_{s\ge H}\sup_{y\in\R^2}v(M+s,y)>0.
\]
If \(G\) is finite, then \eqref{eq:uniform-outlet-tail} holds since
\(|p-q|\le\operatorname{diam}G\) for all \(p,q\in G\).

For the last assertion, set
\[
  n_j=2^j,\ \ 
  G_j=z_j+n_j\{0,\ldots,n_j-1\}^2,\ \ 
  G=\bigcup_{j\ge1}G_j,
\]
where the vectors \(z_j\in\R^2\) are chosen below.
Set \(z_1=(0,0)\). For \(j\ge2\), define
\[
  z_j=\left(\max_{q\in\bigcup_{i<j}G_i}q_1+2^j n_j^2,\ 0\right).
\]
For every \(p\in G_j\) and \(q\in\bigcup_{i<j}G_i\), we have
\[
  |p-q|\ge p_1-q_1\ge (z_j)_1-q_1\ge 2^j n_j^2.
\]
Fix \(q\in G_j\). For \(p\in G_i\) with \(i\ne j\), the choice of the
translations implies
\[
  |p-q|\ge
  \begin{cases}
    2^j n_j^2, & i<j,\\
    2^i n_i^2, & i>j.
  \end{cases}
\]
Since \(\#G_i=n_i^2=4^i\) and \(\sum_{i<j}4^i<4^j\), we obtain
\[
  \sum_{i<j}\sum_{p\in G_i}\frac1{|p-q|}
  \le \frac{\sum_{i<j}n_i^2}{2^j n_j^2}<2^{-j},
  \ \ 
  \sum_{p\in G_i}\frac1{|p-q|}
  \le \frac{n_i^2}{2^i n_i^2}=2^{-i},\ \  i>j.
\]
For \(p=q+n_j(k,\ell)\in G_j\setminus\{q\}\), set
\(m=\max\{|k|,|\ell|\}\). Then \(1\le m\le n_j-1\), \(|p-q|\ge mn_j\), and
\[
  \#\{(k,\ell)\in\mathbb Z^2:\max\{|k|,|\ell|\}=m\}
  =(2m+1)^2-(2m-1)^2=8m.
\]
Together with the bounds for \(i\ne j\), one obtains that
\[
  \sum_{p\in G\setminus\{q\}}\frac1{|p-q|}
  \le \sum_{m=1}^{n_j-1}\frac{8m}{mn_j}
     +2^{-j}+\sum_{i>j}2^{-i}
  \le 9.
\]
This proves \eqref{eq:bounded-outlet-sum}.

Take \(q=z_j\). For integers \(n_j/2\le k<n_j\) and \(0\le\ell<n_j\),
the point \(p=z_j+n_j(k,\ell)\) satisfies
\[
  \frac{n_j^2}{2}\le |p-z_j|=n_j\sqrt{k^2+\ell^2}\le\sqrt{2}\,n_j^2.
\]
There are \(n_j^2/2\) such points. Hence
\[
  \sum_{\substack{p\in G,\ |p-z_j|\ge n_j^2/2}}\frac1{|p-z_j|}
  \ge \frac{n_j^2/2}{\sqrt{2}\,n_j^2}
  =\frac1{2\sqrt{2}}.
\]
For every \(R>0\), choose \(j\) with \(n_j^2/2\ge R\). Then
\[
  \sup_{q\in G}\sum_{\substack{p\in G,\ |p-q|\ge R}}\frac1{|p-q|}
  \ge \frac1{2\sqrt2},
\]
thus \eqref{eq:uniform-outlet-tail} fails.  Taking \(R=s\) in the
preceding estimate, we obtain that
\[
  \frac{C_1}{4}\le \sup_{y\in\R^2}v(M+s,y)\le\frac{\theta}{4},
  \ \  s\ge H.
\]
This completes the proof.
\end{proof}

\section*{Acknowledgments}

This work was partially supported by NSF of China (12171120) and by the Fundamental Research 
Funds for the Central Universities (No. 2023FRFK030022, 2022FRFK060028).

\section*{ Data availability statements}  

We do not analyze or generate any datasets, because our work proceeds within a theoretical 
and mathematical approach.

\section*{ Conflict of interest} 

There is no conflict of interest to declare.

\end{document}